\documentclass[11pt,a4paper]{amsart}

\usepackage{amsmath,amssymb,amsthm,mathtools}
\usepackage{enumerate}
\usepackage{booktabs,array}
\usepackage[utf8]{inputenc}
\usepackage[T1]{fontenc}
\usepackage{geometry}
\usepackage{tikz}
\usetikzlibrary{calc}
\usepackage{hyperref}
\usepackage[all]{xy}

\newtheorem{theorem}{Theorem}[section]
\newtheorem{proposition}[theorem]{Proposition}
\newtheorem{lemma}[theorem]{Lemma}
\newtheorem{corollary}[theorem]{Corollary}
\theoremstyle{definition}
\newtheorem{definition}[theorem]{Definition}
\newtheorem{example}[theorem]{Example}
\theoremstyle{remark}
\newtheorem{remark}[theorem]{Remark}
\theoremstyle{plain}
\newtheorem*{mainthm}{Main Theorem}

\newcommand{\D}{\Delta}
\newcommand{\Dp}[3]{\Delta(#1,#2,#3)}

\newcommand{\DD}{\mathbb{D}}

\newcommand{\Tes}{\mathcal{T}}

\newcommand{\ord}{\operatorname{ord}}
\newcommand{\Stab}{\operatorname{Stab}}

\title[Inclusions of Fuchsian triangle groups]{Inclusions of Fuchsian triangle groups:\\
a geometric perspective}

\author{Ernesto Girondo}
\address{Departamento de Matemáticas, Universidad Autónoma de Madrid and Instituto de Ciencias Matemáticas ICMAT (CSIC-UAM-UCM-UC3M), 28049 Madrid, Spain}
\email{ernesto.girondo@uam.es}

\author{Claudia Muñoz}
\address{Departamento de Matemáticas, Universidad Autónoma de Madrid and Instituto de Ciencias Matemáticas ICMAT (CSIC-UAM-UCM-UC3M), 28049 Madrid, Spain}
\email{claudia.munnoz@uam.es}

\date{}
\subjclass[2020]{Primary 30F35, 20H10; Secondary 51M09, 52C20, 57M12}
\keywords{Fuchsian triangle groups, hyperbolic tessellations, Coxeter decompositions,
branched coverings}

\begin{document}

\begin{abstract}

A hyperbolic triangle group $\Dp abc$ is contained in another group $\D (n_1,n_2,n_3)$ if and only if the triangle with angles $\pi/a,\pi/b,\pi/c$ can be drawn with its vertices at suitable vertices of the tessellation of the hyperbolic plane obtained from the triangle with angles $\pi/n_1,\pi/n_2,\pi/n_3$ by successive reflections in the sides. Building on this observation, we give a proof of Singerman's classification in which every step is a statement about that tessellation.

\end{abstract}

\maketitle

\section{Introduction}
\label{sec:intro}

For integers $n_1,n_2,n_3\geq2$ with $\frac1{n_1}+\frac1{n_2}+\frac1{n_3}<1$, the \emph{triangle group} $\Dp{n_1}{n_2}{n_3}$ is generated by the rotations through $\frac{2\pi}{n_1}$, $\frac{2\pi}{n_2}$ and $\frac{2\pi}{n_3}$ about the vertices of a hyperbolic triangle with angles $\frac{\pi}{n_1}$, $\frac{\pi}{n_2}$ and $\frac{\pi}{n_3}$ respectively. The inclusions of triangle groups $\Dp{a}{b}{c}\subset\Dp{n_1}{n_2}{n_3}$, necessarily of finite index $k\geq 2$, were classified by Singerman~\cite{Singerman1972}:

\begin{mainthm} \label{thm:main}
Up to reordering the periods, all the inclusions between hyperbolic triangle groups are the eight \emph{basic} ones
\begin{center}
\renewcommand{\arraystretch}{1.15}\small\upshape
\begin{tabular}{lll@{\qquad}lll}
M & $\Dp{s}{s}{t}\subset\Dp{2}{s}{2t}$ & $k=2$ &
R$_2$ & $\Dp{2}{7}{7}\subset\Dp{2}{3}{7}$ & $k=9$\\
B & $\Dp{t}{t}{t}\subset\Dp{3}{3}{t}$ & $k=3$ &
R$_3$ & $\Dp{3}{8}{8}\subset\Dp{2}{3}{8}$ & $k=10$\\
T$_1$ & $\Dp{2}{t}{2t}\subset\Dp{2}{3}{2t}$ & $k=3$ &
R$_5$ & $\Dp{4}{4}{5}\subset\Dp{2}{4}{5}$ & $k=6$\\
T$_2$ & $\Dp{3}{t}{3t}\subset\Dp{2}{3}{3t}$ & $k=4$ &
R$_7$ & $\Dp{3}{3}{7}\subset\Dp{2}{3}{7}$ & $k=8$
\end{tabular}
\end{center}
(for all values of the parameters making both signatures hyperbolic) and six compositions of them: \textup{BM, MM, MT, BR$_7$, MMT and BT$_2$} (detailed in Table~\ref{tab:candidates}).
\end{mainthm}

The names of the inclusions come from~\cite{Girondo2003}, where they were read as surgeries on regular dessins d'enfants: M is \emph{medial}, B is \emph{barycentral}, T$_1$ and T$_2$ are the two \emph{truncations}, and R$_j$ are the \emph{rigid} ones. These inclusions are relevant in different contexts. They are the reason why some triangle groups are not maximal among Fuchsian groups, which was Singerman's initial motivation in~\cite{Singerman1972}. If a compact Riemann surface $S$ is uniformized by a normal subgroup $K$ of a triangle group $\Delta$, then $\Delta/K$ acts on $S$ as a group of automorphisms, and it is the full automorphism group of $S$ unless $\Delta$ is contained in a larger triangle group in which $K$ is still normal. Thus, the list decides when a regular dessin d'enfant has more symmetries than those visible in its definition~\cite{Girondo2003, GirondoGonzalez}. Moreover, each inclusion also induces a covering between spheres branched over three points, that is, a Belyi function, and in this form the inclusions give algebraic transformations of Gauss hypergeometric functions~\cite{Goursat1881,Vidunas2005,Vidunas2009}. Additionally, these inclusions also organize the commensurability classes of arithmetic triangle groups~\cite{Takeuchi1977b,Takeuchi1977a}.

Let $\Tes$ be the tessellation of the unit disc $\DD$ obtained from a triangle of angles $\pi/n_1$, $\pi/n_2$, $\pi/n_3$ by the successive reflections in its sides. Our starting point is an elementary observation (types and periods are defined in Section~\ref{sec:prelim}):

\begin{quote}
    \textbf{Proposition~\ref{prop:crit}}: $\Dp{a}{b}{c}\subset\Dp{n_1}{n_2}{n_3}$ if and only if three vertices of the tessellation $\Tes$ describe a triangle with angles $\pi/a,\pi/b,\pi/c$, and for $x\in\{a,b,c\}$ the period of the vertex with angle $\pi/x$ is divisible by $x$.
\end{quote}

\begin{figure}[t]
\centering
\includegraphics{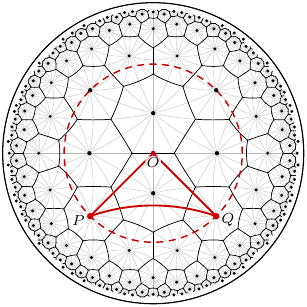}\qquad\qquad\includegraphics{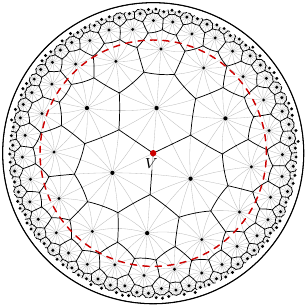}
\caption{
One coincidence and one near miss. \textbf{Left:} The geometric coincidence behind the rigid inclusion R$_2$.  Let $\lambda$ be the length of one of the two equal sides of the triangle of $\Dp277$, then the dashed circle of radius $\lambda$ centered at $O$ passes exactly through some centers of heptagons of the tessellation defined by $\Dp237$. Particularly, it passes through $P$ and $Q$ and the triangle $OPQ$ has angles $\frac\pi2$, $\frac\pi7$ and $\frac\pi7$. \textbf{Right:} The spurious candidate $\Dp377\not\subset\Dp237$. Let $\lambda$ be the length of one of the two equal sides of the triangle of $\Dp377$, then the dashed circle of radius $\lambda$ centered at $V$ does not pass through any center of a heptagon, so the triangle that would determine this inclusion cannot be drawn (Proposition~\ref{prop:X3}).
}
\label{fig:emblem}
\end{figure}

 We find the candidates by \emph{counting} vertices on the quotient sphere in Sections~\ref{sec:arith}--\ref{sec:enum}, and decide each of them by \emph{measuring} distances in Sections~\ref{sec:crit}--\ref{sec:nonexist}. The classification thus becomes a question about which lengths occur as distances in the tessellation, and the list acquires a simple geometric meaning. The rigid inclusions R$_2$, R$_3$, R$_5$ and R$_7$ are \emph{coincidences}: they occur by the existence of some trigonometric identity that makes the sides of this triangle equal to distances in $\Tes$. The spurious candidates, which pass the counting conditions without being inclusions, are \emph{near misses}: a length they require falls into a gap in the admissible set of distances (see Figure~\ref{fig:emblem}).

The list has been obtained before in several ways, which we recall briefly. Some are geometric, but they only reach the inclusions whose triangle is a union of tiles. The others rely on arguments with permutations, computer algebra or arithmetic.

\subsection{A short history}
\label{ssec:previous}
\emph{Schwarz (1873) and Goursat (1881).} The question of which triangles are unions of reflected copies of a smaller one goes back to the study of the hypergeometric equation. Schwarz used triangle tessellations to find its algebraic cases~\cite{Schwarz1873}, and Goursat gave a collection of rational transformations of degrees $3$, $4$ and $6$ between hypergeometric equations~\cite{Goursat1881}, which in the hyperbolic case correspond to inclusions of triangle groups.

\emph{Hodgkinson (1917--1920).} Hodgkinson showed that the tile of such a decomposition is right-angled~\cite{Hodgkinson1917}, and in~\cite{Hodgkinson1920} applied Euler's formula to ``the closed polyhedron consisting of the triangle and its reverse face'', obtaining, in the tiled case, our counting conditions (C2), (C3) of Proposition \ref{prop:arith} (see Remark~\ref{rem:hist}). He decided among their solutions ``upon inspection of the figures''.

\emph{Singerman (1970--1972).} Singerman's classification~\cite{Singerman1972} uses the correspondence between finite-index subgroups and transitive permutation representations~\cite{Singerman1970}. His permutations for the eleven non-normal inclusions remain the most economical proof of existence. The exclusions are outlined case by case, and $\Dp{3}{7}{7}\subset\Dp{2}{3}{7}$ calls for a search among transitive actions of degree~$16$.

\emph{Takeuchi (1977).} During his determination of the arithmetic triangle groups~\cite{Takeuchi1977b,Takeuchi1977a}, Takeuchi recovers most inclusions among them, completing the diagrams with~\cite{Singerman1972}. Arithmeticity excludes some candidates in \autoref{tab:candidates}: $\Dp{3}{7}{7}$ is not arithmetic while $\Dp{2}{3}{7}$ is, $\Dp{5}{5}{5}$ and $\Dp{2}{4}{5}$ have different quaternion algebras, but only among finitely many groups.

\emph{Felikson (1998) and Broughton et al.\ (2000).} Coxeter decompositions of triangles were classified by hand~\cite{Felikson1998} and  computer~\cite{BHMM2000}. Only eight of the fourteen inclusions arise in this way (those marked as divisible in Table~\ref{tab:candidates}). The other six are invisible to tilings, and so is the difference between them and the spurious candidates: R$_7$ and $\Dp{3}{7}{7}\subset\Dp{2}{3}{7}$ ($k=8$, $16$) appear in Hodgkinson's solutions and in Felikson's proof, as the two solutions of the same equation~\cite[Lemma~5]{Felikson1998}, and both are discarded, correctly, as decompositions, in each case by the inspection of a picture of the tessellation $\{7,3\}$, formed by regular heptagons of angle $2\pi/3$.

\emph{Kitaev (2005) and Vidūnas (2005--2009).} Kitaev obtained the Belyi function of R$_7$ from its dessin~\cite{Kitaev2003}, and Vidūnas classified the algebraic transformations of hypergeometric functions and computed the corresponding Belyi functions with Gröbner bases~\cite{Vidunas2005,Vidunas2009}. His candidates come from a count amounting to (C2), (C3), but without (C1). The four spurious candidates are marked ``no covering'': the polynomial system for a rational function with the prescribed branching pattern, solved by the algorithm of~\cite[\S3]{Vidunas2005}, has no solution.

\emph{The Hurwitz problem (1984--2006).} By~\cite{Singerman1970} the spurious candidates are non-realizable branch data for coverings of the form $\mathbb{S}^2\to \mathbb{S}^2$. That of $\Dp{3}{t}{t}\subset\Dp{2}{3}{2t}$ is an example of~\cite{EKS1984}. The non-realizability of the data of $\Dp{2t}{3t}{6t}\subset\Dp{2}{3}{6t}$ and $\Dp555\subset\Dp245$ follows from results of~\cite{PP2006}, and both appear in Zheng's table of degree $\le 10$~\cite{Zheng2006}. The datum of $\Delta(3,7,7)\subset\Delta(2,3,7)$ has degree $16$ and partitions $(2^8)$, $(3^5,1)$, $(7^2,1^2)$. It is not covered by these results, and we have not found it in the published lists.

\subsection{What this paper adds}
The paper makes three contributions.

The first is a single, unifying criterion for all the cases. Some of the approaches above are also geometric, but they all ask whether the triangle with angles $\pi/a$, $\pi/b$, $\pi/c$ is a union of tiles. For six of the fourteen inclusions it is not, and then these approaches give neither a certificate of the existence nor a way to separate the six inclusions from the spurious candidates. Asking only for the vertices (Proposition~\ref{prop:crit}) removes this obstacle, and existence and non-existence become the same question. The eight basic inclusions are certified by showing explicit vertices and a computation of distances, and the six compositions, being chains of basic inclusions, need no further check.

The second is a transparent form of the count. The counting conditions of Section~\ref{sec:arith} transplant Hodgkinson's count to the quotient sphere, and we claim no novelty for them, nor for the list of candidates, which is implicit in~\cite{Vidunas2005}. What we point out now is that they amount to the Euclidean division of the index by each period (Corollary~\ref{cor:floor}). This reduces the search for candidates to one equation and a choice of divisors, and makes the proof of Theorem~\ref{thm:enum} a uniform case analysis.

The third is a common geometric reason for the four spurious cases. In each of them a required length falls into a gap in the set of distances between centers of a regular tessellation, which we prove by elementary hyperbolic geometry. For $\Delta(3,7,7)\not\subset\Delta(2,3,7)$, this seems to be the first proof that is neither a search nor an arithmetic argument: a search among permutations, as in~\cite{Singerman1972}, settles the question, but it does not give the reason.

Section~\ref{sec:prelim} collects preliminaries on triangle groups. Sections~\ref{sec:arith}--\ref{sec:enum} count and produce the complete list of candidates. Sections~\ref{sec:crit}--\ref{sec:nonexist} measure and decide them, and the proof of the Main Theorem is assembled at the end of Section~\ref{sec:nonexist}.

\section{Preliminaries}\label{sec:prelim}

Let $T$ be a hyperbolic triangle with angles $\pi/n_1$, $\pi/n_2$ and $\pi/n_3$, where $n_1,n_2,n_3$ are integers greater than 1. Let $\Delta^*=\Delta^\pm(n_1,n_2,n_3)$ be the (extended) triangle group, generated by the reflections in the sides of $T$. By Poincaré's theorem, the $\D^*$-images of $T$ are the tiles of a tessellation $\Tes$ of $\DD$ (see~\cite[Ch.~9--10]{Beardon}). These tiles fall into two classes: the images of $T$ under the orientation-preserving elements of $\Delta^*$ and the images of $T$ under the orientation-reversing ones, and adjacent tiles belong to different classes. We say that the tiles in the same class have the same \emph{orientation}. 

The (Fuchsian) triangle group  $\Delta(n_1,n_2,n_3)$ is the index two subgroup given by the orientation-preserving elements of $\Delta^*$, which are the words of even length in the three reflections in the sides of $T$. Obviously, $\Delta(n_1,n_2,n_3)$ is generated by the three products of two of these three reflections, which are rotations through angles $2\pi/n_1$, $2\pi/n_2$ and $2\pi/n_3$ about the three vertices of $T$. As $\Delta^*$ acts simply transitively on the tiles of $\Tes$,  $\Delta(n_1,n_2,n_3)$ does so on  the tiles of a fixed orientation. A fundamental domain of $\Delta(n_1,n_2,n_3)$ is given by the union of $T$ with its mirror image in one of its sides.  The triple $(n_1,n_2,n_3)$ is the \emph{signature}, which we can assume to be ordered in such a way that $n_1\le  n_2\le  n_3$ (an ordering convention that we may sometimes not follow for the signature of a triangle subgroup). Once the signature has a chosen order, we denote the corresponding vertices of $T$ as $z_1, z_2$ and $z_3$. Notice that the assumption that the triangle $T$ is hyperbolic requires  $\frac1{n_1}+\frac1{n_2}+\frac1{n_3}<1$. We then say that the signature is \emph{hyperbolic}. In particular $n_2>2$ and $n_3>3$.
 
 The vertices of $\mathcal{T}$ belong to the  $\Delta(n_1,n_2,n_3)$-orbits of the three vertices of $T$, so a vertex $z$ of $\mathcal{T}$ has a well-defined \emph{type} $j\in \{1,2,3\}$, according to the vertex $z_j$ that belongs to the orbit it lies in, and \emph{period} $n_j$. Around a vertex $z$ of period $n$ there are exactly $2n$ tiles, $n$ of each orientation. We say that the type of a vertex is \emph{divisible} by $d$ when its associated  period is.

\begin{proposition}
\label{prop:elliptic}
Let $\Delta=\Dp{n_1}{n_2}{n_3}$ and let $\Tes$ be its tessellation.
\begin{enumerate}[\normalfont(i)]
\item If a non-trivial element $g\in\Delta$ fixes a point $z\in\DD$, then $z$ is a vertex of $\Tes$, and $g$ is a rotation about $z$ through an angle $2\pi l/n$, $0<l<n$, where $n$ is the period of $z$.
\item Conversely, if $z$ is a vertex of $\Tes$ with period $n$, a rotation about $z$ through a multiple of $2\pi/n$ belongs to $\Delta$. Additionally, $\Stab_\Delta(z)$ is a cyclic group of order $n$, generated by the rotation through $2\pi/n$ about $z$.
\end{enumerate}
In particular, for $d\ge  2$, the rotation through $2\pi/d$ about $z\in\DD$ belongs to $\Delta$ if and only if $z$ is a vertex of $\Tes$ whose period is divisible by $d$.
\end{proposition}

\begin{proof}
Every element of $\Delta\subset\Delta^*$ maps tiles to tiles, and the identity is the only one that maps a tile to itself, because $\Delta^*$ acts simply transitively on the tiles.

Given $g\in\Delta$, assume that $g(z)= z$. If $z$ were interior to a tile $T'$, then $g(T')$ would be a tile of $\mathcal{T}$ containing $z$ in its interior. Since distinct tiles have disjoint interiors, $g(T')=T'$, hence $g=1$. If $z$ were interior to a side of $T'$, $g$ would permute the two tiles that contain $z$. But it cannot fix them, as before, and it cannot exchange them, because they have opposite orientations and $g$ preserves orientation. Hence, $z$ must be a vertex of $\Tes$.

If $z$ has type $j$, then $z=h(z_j)$ for some $h\in\Delta$. Consequently,  $\Delta$ contains $h\nu_jh^{-1}$, the rotation through $2\pi/n_j$ about $z$, where $\nu_j$ is the generator of $\Delta$ fixing $z_j$. On the other hand, $\Stab_\Delta(z)$ permutes the $n_j$ tiles of one orientation around $z$, and the identity is the only one that fixes any of them, so $|\Stab_\Delta(z)|\le  n_j$. Therefore, $\Stab_\Delta(z)$ is the cyclic group of order $n_j$ generated by the previous rotation, which proves (ii), and its non-trivial elements are the rotations about $z$ through $2\pi l/n_j$, $0<l<n_j$, which completes (i).

Finally, by (i) a rotation through $2\pi/d$ about $z$ belongs to $\Delta$ only if $z$ is a vertex of some type $j$ and period $n_j$, and $\frac1d=\frac ln_j$ with $0<l<n_j$ (that is, $n_j=ld$). Conversely, if $d\mid n_j$, the rotation through $2\pi/d$ about $z$ is the $(n_j/d)$-th power of the rotation through $2\pi/n_j$, which belongs to $\Delta$ by (ii).
\end{proof}

 The quotient map $\pi:\DD \to \DD/\Dp{n_1}{n_2}{n_3}$ is a  covering, ramified with orders $n_1, n_2$ and $n_3$ precisely at the vertices of type 1, 2 and 3 of $\mathcal{T}$, respectively. The quotient space $\DD/\Dp{n_1}{n_2}{n_3}$ is the \emph{double} of the triangle $T$ we started with (two copies of $T$ glued along their boundaries). It is an orbifold of genus zero with three cone points $P_1,P_2,P_3$ of orders $n_1,n_2,n_3$ (the images of the vertices $z_1,z_2,z_3$ of $T$) and its \emph{canonical triangulation} consists of the $\pi$-images of $T$ and of its mirror image $\overline T$.

Properly speaking, the signature corresponds to a conjugacy class of subgroups of $\mathrm{PSL}(2,\mathbb R)$: two triangle groups of the same signature are conjugate by the orientation-preserving isometry of $\mathbb{D}$ that identifies their underlying triangles. Accordingly, when we write $\Dp abc\subset\Dp {n_1}{n_2}{n_3}$ we mean that any triangle group of signature $(n_1,n_2,n_3)$ contains a subgroup in the conjugacy class of triangle groups of signature $(a,b,c)$. Thus,  what the Main Theorem classifies are pairs of signatures. We do not count the conjugacy classes of subgroups of $\Dp{n_1}{n_2}{n_3}$ realizing each pair.

Throughout, an inclusion $\Delta_1=\Delta(a,b,c)\subset\Delta_2=\Delta(n_1,n_2,n_3)$ has index $k\ge  2$, and we denote by $T_2$ the underlying triangle in the construction of the outer group $\Delta_2$, with associated tessellation $\mathcal{T}$, and $T_1$ a triangle underlying a representative of one  conjugacy class of $\Delta_1$ contained in $\Delta_2$. 

If $\{g_1,\ldots,g_k\}$ is a right transversal of $\Delta_1$ in $\Delta_2$, the union of translates $g_l(Q)$ ($1\le l \le k$) of a fundamental domain $Q$ of $\Delta_2$ is a fundamental domain of $\Delta_1$.  Since the area of a fundamental domain of $\Delta_j$ is $2\operatorname{Area}(T_j)$, by the Gauss--Bonnet formula we get
\begin{equation}
\label{eq:index}
  k=\frac{1-\frac1a-\frac1b-\frac1c}{1-\frac1{n_1}-\frac1{n_2}-\frac1{n_3}}.
\end{equation}

\section{The counting conditions}
\label{sec:arith}

 An inclusion $\D_1 \subset\D_2$ of triangle groups naturally induces a holomorphic map of degree $k$
$$\begin{array}{rcl}
f: S_1=\DD/ \D_1  & \longrightarrow & \DD/\D_2 =  S_2 \\
\D_1x & \longmapsto &\D_2x
\end{array}$$
making the diagram below commutative, where $\pi_i:\mathbb{D}\longrightarrow S_i$ ($i=1,2$) is the canonical projection:
$$
\xymatrix{
\DD \ar[dr]^{\pi_2}
  \ar[d]_{\pi_1}  & \\ S_1 \ar[r]_{f} & S_2  \\
}
$$ 

The $\D_2$-orbit of a point with trivial stabilizer splits into $k$ orbits of $\D_1$, one for each coset. Since the projections $\pi_i$ have local degree $|\text{Stab}_{\Delta_i}(z)|$ at $z$, the ramification index of $f$ at $\overline z=\Delta_1z$ is $|\Stab_{\D_2}(z)|/|\Stab_{\D_1}(z)|$, as $\pi_2=f\circ\pi_1 $. Notice also that $\Stab_{\D_1}(z)$ is a subgroup of $\Stab_{\D_2}(z)$, so both stabilizers are trivial when $z$ is not a vertex of $\mathcal{T}$ (see Proposition \autoref{prop:elliptic}) and $f$ is unbranched at $\overline z$. If $z$ is a vertex of $\mathcal{T}$ of period $n$, $\Stab_{\Delta_2}(z)$ is a cyclic group of order $n$ and $x=|\Stab_{\Delta_1}(z)|$ is a divisor of $n$. In this case, the ramification index of $f$ at $\overline z$ is $n/x$, thus $\overline z$ is a cone point of $S_1$, of order $x$, when $x>1$. Moreover, since every elliptic element in $\Delta_1\subset \Delta_2$ fixes a vertex of $\mathcal{T}$ by Proposition \autoref{prop:elliptic}, the cone points of $S_1$ are images of some vertices of $\mathcal{T}$ under the projection $\pi_1$.

Since $f$ is a covering of degree $k$ away from $P_1,P_2,P_3$, the canonical triangulation $\mathcal{T}_2$ of $S_2$ pulls back to a triangulation $\mathcal{T}_1$ of $S_1$, with $2k$ triangles and $3k$ edges, whose vertices are the $f$-preimages of $P_1,P_2,P_3$,  that is, the images of the vertices of $\mathcal{T}$ by $\pi_1$, which include the three cone points of $S_1$. A vertex $z$ of $\mathcal{T}_1$ has type $j$ if $f$ maps it to $P_j$, i.e. if it is the image of a vertex of $\mathcal{T}$ that belongs to the orbit of $z_j$. Around $z$, there are twice as many triangles of $\mathcal{T}_1$ as the ramification index of $f$ at that point, all of them sharing one corner there.

\begin{definition} \label{def:data}
Denote by $N_j$ the number of vertices of $\Tes_1$ of type $j\in\{ 1,2,3\}$ which are not cone points of $S_1$ (the \emph{regular} vertices), and by $I_j$ the set of cone points of $S_1$ of type $j$.   If $\ord(X)\in\{a,b,c\}$ denotes the order of the cone point $X\in I_j$, the \emph{weight} of $X$ is $w(X)=n_j/\ord(X)$, i.e., the ramification index of $f$ at $X$, and $W_j=\sum_{X\in I_j}w(X)$.
\end{definition}

Each of the three cone points of $S_1$, whose orders are $a$, $b$ and $c$, has a type. This correspondence between the periods $a,b,c$ and the types, encoded in an element of $\{1,2,3\}^3$, is the \emph{assignment} of the inclusion. The number of cone points of type $j$ is denoted $\mu_j$, so $\mu_1+\mu_2+\mu_3=3$. 
\begin{example}
\label{ex:R2}

Consider the inclusion $\Delta_1=\Dp277\subset\Dp237=\Delta_2$ of index $k=9$ (the rigid inclusion R$_2$, whose existence is shown in Section~\ref{sec:exist}) and take the solid triangle $T_1$ in \autoref{fig:example}, with angles $\pi/2$ at $O$ and $\pi/7$ at $P$ and $Q$. The quadrilateral $D$ of vertices $OPO^*Q$ is a fundamental domain of $\Delta_1$, given by the union of $T_1$ and its mirror image $\overline{T_1}$, of vertices $O^*PQ$. The rotations through $2\pi/7$ around $P$ and $Q$ identify the side $PO$ with $PO^*$ and $QO$ with $QO^*$ respectively. With these identifications $D$ describes $S_1$ and the tiles of the tessellation $\mathcal{T}$ defined by $\Delta(2,3,7)$ that meet $D$, which is cut along its sides, become the $18$ triangles of $\mathcal{T}_1$ (right-hand side of Figure~\ref{fig:example}).

\begin{figure}[!htbp]
\centering
\includegraphics{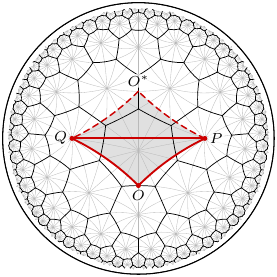}\qquad\includegraphics{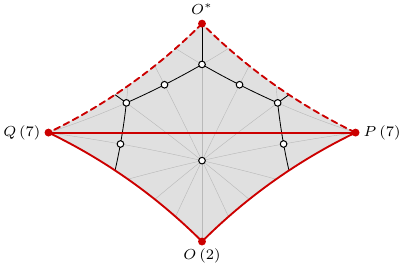}
\caption{$\Dp277\subset\Dp237$, with index $k=9$. \textbf{Left:} the triangle $T_1=OPQ$ (solid) and its mirror image $O^*PQ$ (dashed) in the tessellation $\Tes$ determined by $\Dp237$. Both together form a fundamental domain $D$ of $\Dp277$, the shaded quadrilateral. \textbf{Right:} $D$ enlarged. The rotations about $P$ and $Q$ identify the edges $PO$ with $PO^*$ and $QO$ with $QO^*$, yielding a quotient space $S_1$, with triangulation $\Tes_1$ obtained by projecting $\Tes$ to the quotient space. Filled dots are the cone points of $S_1$, with their orders in brackets, and open dots are the regular vertices of $\Tes_1$.}
\label{fig:example}
\end{figure}

The cone points of $S_1$ are the images of $O$, $P$ and $Q$ under the projection $D\to\DD/\Dp277$, of orders $2,7,7$. Divisibility forces the assignment to be $(1,3,3)$, so $\mu_1=1$, $\mu_2=0$ and $\mu_3=2$. As each cone point has the same order as the period of its type, the three weights equal $1$, and we have $W_1=1$, $W_2=0$ and $W_3=2$. The other vertices of $\Tes$ in $D$ lie in its interior, and each of them gives a regular vertex of $\Tes_1$: four of type $1$, three of type $2$ and one of type $3$ (that is, $N_1=4$, $N_2=3$ and $N_3=1$), with $4$, $6$ and $14$ triangles around them, respectively.
\end{example}

 This example reveals some conditions on the assignment determined by the inclusion of triangle groups:

\begin{proposition}
\label{prop:arith}
For an inclusion $\Delta(a,b,c)\subset \Delta(n_1,n_2,n_3)$ of index $k$:
\begin{enumerate}[\normalfont(C1)]
\item $\ord(X)\in\{a,b,c\}$ divides  $n_j$ for every $X\in I_j$.
\item For every type $j\in\{1,2,3\}$,  $k=n_j\,N_j+W_j$.
\item $N_1+N_2+N_3=k-1$.
\end{enumerate}
\end{proposition}

\begin{proof}
    (C1) has already been shown above.

    (C2): Each of the $2k$ triangles of the triangulation $\mathcal{T}_1$ above has exactly one corner of type $j$. A regular vertex of type $j$ has ramification index $n_j$, so it carries $2n_j$ of these corners. A cone point $X\in I_j$ has ramification index $w(X)$, so it carries $2w(X)$ of them. Hence, $2k=2n_j N_j+2W_j$.

    (C3): By Euler's formula, $\mathcal{T}_1$ has $2+3k-2k=k+2$ vertices and, as three of them are the cone points of $S_1$, the number of regular vertices is $N_1+N_2+N_3=k-1$.
\end{proof}

\begin{remark}
\label{rem:hist}
(C2) describes the cycle structure of the monodromy and (C3) is Riemann--Hurwitz. When $T_1$ is a union of tiles and $T_2$ has angles $\pi/2,\pi/p,\pi/q$ (Hodgkinson's notation), (C2) and (C3) are exactly the Hodgkinson's equations~\cite[\S II]{Hodgkinson1920}. In order to obtain this equations, he counts the vertices of each type in the sides of $T_1$ ($a_1,b_1,c_1$) and in its interior ($a_2,b_2,c_2$). Since $S_1$ is the double of $T_1$, his combinations $a=a_1+2a_2$, $b=b_1+2b_2$, $c=c_1+2c_2$ are our $N_1,N_2,N_3$ (for $(n_1,n_2,n_3)=(2,p,q)$), and his $l,m,n$, the numbers of copies of $\pi/2,\pi/p,\pi/q$ at the corners of $T_1$, are our $W_1,W_2,W_3$. Since he allowed corners with angles such as $2\pi/7$, (C1) is absent. Similar counts are in~\cite[\S3]{BHMM2000} and~\cite[Lemma~2.2]{Vidunas2005}. Condition (C1) is what separates triangle groups from Schwarz triangles: without it, Hodgkinson's equations for $\Dp{2}{3}{7}$ have the further solutions $k=2,3,4,6,10,12,18$, in which some corner of $T_1$ would have an angle such as $2\pi/7$ or $2\pi/3$. The one with $k=10$ is realized by the decomposition of $(\frac\pi3,\frac\pi7,\frac{2\pi}7)$ into ten tiles~\cite[Fig.~8.7]{Felikson1998}.
\end{remark}

\begin{corollary}\label{cor:floor}
Let $(n_1,n_2,n_3)$ be a hyperbolic signature, let $k\ge  2$, and suppose that the numbers $N_j,W_j\ge  0$ satisfy the conditions \textup{(C2)} and \textup{(C3)}. Then, for each type $j$, $N_j=\lfloor k/n_j\rfloor$ and $W_j$ is the remainder of the division of $k$ by $n_j$, that is, \textup{(C2)} describes the Euclidean division of $k$ by $n_j$.
\end{corollary}

\begin{proof}
By (C2), $N_j=(k-W_j)/n_j\le  k/n_j$, and since $N_j$ is an integer, $N_j\le \lfloor k/n_j\rfloor$. By (C3) and the hyperbolicity of $(n_1,n_2,n_3)$,
$$k-1=N_1+N_2+N_3\le \sum_{j=1}^3\Big\lfloor\frac k{n_j}\Big\rfloor\le  k\Big(\frac1{n_1}+\frac1{n_2}+\frac1{n_3}\Big)<k.$$

The sum of the integer parts is an integer smaller than $k$, so it is at most $k-1$ and the first inequality is an equality. Since $N_j\le \lfloor k/n_j\rfloor$ for each $j$, this gives $N_j=\lfloor k/n_j\rfloor$. Then, substituting in (C2), $W_j=k-n_j\lfloor k/n_j\rfloor$, which is the remainder of the division of $k$ by $n_j$.
\end{proof}

Thus, the regular vertices of each type are as many as fit, and the remainder is the total weight of the cone points of that type. In Example~\ref{ex:R2}, for instance, $N_1=\lfloor 9/2\rfloor=4$, $N_2=\lfloor 9/3\rfloor=3$, $N_3=\lfloor 9/7\rfloor=1$, and $W_j=1,0,2$ are the remainders of $k=9$ divided by $n_1=2$, $n_2=3$ and $n_3=7$.

\section{Solving the conditions}
\label{sec:enum}

A pair of hyperbolic signatures $(a,b,c)$, $(n_1,n_2,n_3)$ is \emph{admissible} if there exist an integer $k\ge 2$ and an assignment of the periods $a,b,c$ to the types $1,2,3$ such that conditions (C1)-(C3) hold for some integers $N_j\ge  0$, where $I_j$ and $W_j$ are determined by the assignment as in Definition \ref{def:data}.

The next lemma reduces admissibility to a condition on $k$ and the outer periods, plus a choice of weights of the three cone points. Throughout, for a type $j$ and an index $k\geq 2$, $r_j$ denotes the remainder of the division of $k$ by $n_j$, and a \emph{weight of type $j$} is a divisor of $n_j$.

\begin{lemma}
\label{lem:reform}
Let $(n_1,n_2,n_3)$ be a hyperbolic signature and $k\ge 2$. A signature $(a,b,c)$ forms an admissible pair of index $k$ with $(n_1,n_2,n_3)$ if and only if $k$ satisfies
\begin{equation}
\label{eq:floor}
  \Big\lfloor\frac k{n_1}\Big\rfloor+\Big\lfloor\frac k{n_2}\Big\rfloor+\Big\lfloor\frac k{n_3}\Big\rfloor=k-1
\end{equation}
and $a,b,c$ are the numbers $n_j/w$, where, for each type $j\in\{1,2,3\}$, $w$ runs over a number $\mu_j=|I_j|$ of weights of type $j$ adding up to $r_j$, with
\begin{equation}
\label{eq:three}
  \mu_1+\mu_2+\mu_3=3 .
\end{equation}
Moreover, any such collection of weights gives a hyperbolic signature $(a,b,c)$.
\end{lemma}

\begin{proof}
Let $(a,b,c)$, $(n_1,n_2,n_3)$ be an admissible pair of index $k$, and $\mu_j$ the number of cone points of type $j$. Since all the conditions of Proposition \autoref{prop:arith} are satisfied, $N_j=\lfloor k/n_j\rfloor$ and $W_j=r_j$ by Corollary \autoref{cor:floor}. Then, (C3) becomes (\ref{eq:floor}). The weight $w(X)=n_j/\ord(X)$ of a cone point $X$ of type $j$ is a divisor of $n_j$ by (C1). The weights of the cone points of this type add up to $W_j=r_j$, and the cone points are three in total, with orders $\ord(X)=n_j/w(X)$ equal to $a,b,c$.

Conversely, given $k$ and weights as in the statement, assign to type $j$ the periods $n_j/w$, where $w$ runs over the chosen weights of type $j$, and put $N_j=\lfloor k/n_j\rfloor$. Then (C1) holds because each $n_j/w$ divides $n_j$, (C2) holds because the weights of type $j$ add up to $r_j=k-n_jN_j$, and (C3) is \eqref{eq:floor}. Finally,
$$\frac1a+\frac1b+\frac1c=\sum_{j=1}^3\frac{r_j}{n_j}
  =\sum_{j=1}^3\Big(\frac k{n_j}-\Big\lfloor\frac k{n_j}\Big\rfloor\Big)
  =1-k\Big(1-\frac1{n_1}-\frac1{n_2}-\frac1{n_3}\Big),$$
which is less than $1$, so $(a,b,c)$ is hyperbolic, and we recover equality \eqref{eq:index}.
\end{proof}

Equation \eqref{eq:floor} is part of \cite[Lemma 2.2]{Vidunas2005}, in Vidūnas's classification of algebraic transformations of hyperbolic hypergeometric functions (see also \cite[\S 9]{Vidunas2009}).

\begin{theorem}
\label{thm:enum}
Up to reordering the periods $a,b,c$, the admissible pairs are exactly those of
Table~\ref{tab:candidates}.

\begin{table}[h]
\centering\small
\renewcommand{\arraystretch}{1.15}
\begin{tabular}{llcll}
\toprule
 & $\Dp{a}{b}{c}\subset\Dp{n_1}{n_2}{n_3}$ & $k$ & parameter & status \\
\midrule
M   & $\Dp{s}{s}{t}\subset\Dp{2}{s}{2t}$ & 2 & $\tfrac2s+\tfrac1t<1$ & inclusion, divisible \\
B   & $\Dp{t}{t}{t}\subset\Dp{3}{3}{t}$ & 3 & $t\ge  4$ & inclusion \\
T$_1$ & $\Dp{2}{t}{2t}\subset\Dp{2}{3}{2t}$ & 3 & $t\ge  4$ & inclusion, divisible \\
T$_2$ & $\Dp{3}{t}{3t}\subset\Dp{2}{3}{3t}$ & 4 & $t\ge  3$ & inclusion, divisible \\
BM  & $\Dp{t}{t}{t}\subset\Dp{2}{3}{2t}$ & 6 & $t\ge  4$ & inclusion, divisible \\
MM  & $\Dp{t}{2t}{2t}\subset\Dp{2}{4}{2t}$ & 4 & $t\ge  3$ & inclusion, divisible \\
MT  & $\Dp{t}{4t}{4t}\subset\Dp{2}{3}{4t}$ & 6 & $t\ge  2$ & inclusion, divisible \\
X$_1$ & $\Dp{3}{t}{t}\subset\Dp{2}{3}{2t}$ & 4 & $t\ge  4$ & spurious \\
X$_2$ & $\Dp{2t}{3t}{6t}\subset\Dp{2}{3}{6t}$ & 6 & $t\ge  2$ & spurious \\
\midrule
R$_7$ & $\Dp{3}{3}{7}\subset\Dp{2}{3}{7}$ & 8 & & inclusion \\
R$_2$ & $\Dp{2}{7}{7}\subset\Dp{2}{3}{7}$ & 9 & & inclusion \\
X$_3$ & $\Dp{3}{7}{7}\subset\Dp{2}{3}{7}$ & 16 & & spurious \\
BR$_7$ & $\Dp{7}{7}{7}\subset\Dp{2}{3}{7}$ & 24 & & inclusion, divisible \\
R$_3$ & $\Dp{3}{8}{8}\subset\Dp{2}{3}{8}$ & 10 & & inclusion \\
MMT & $\Dp{4}{8}{8}\subset\Dp{2}{3}{8}$ & 12 & & inclusion, divisible \\
BT$_2$ & $\Dp{9}{9}{9}\subset\Dp{2}{3}{9}$ & 12 & & inclusion \\
R$_5$ & $\Dp{4}{4}{5}\subset\Dp{2}{4}{5}$ & 6 & & inclusion \\
X$_4$ & $\Dp{5}{5}{5}\subset\Dp{2}{4}{5}$ & 8 & & spurious \\
\bottomrule
\end{tabular}
\medskip
\caption{All the admissible pairs: nine families ($N_3=0$) and nine isolated pairs ($N_3\ge  1$). The status is established in Sections~\ref{sec:exist} and~\ref{sec:nonexist}. The term \emph{divisible} applies to a confirmed  inclusion such that the triangle of the subgroup is a union of tiles of $\Tes$ (see Section~\ref{sec:crit}). The status reads \emph{spurious} when a combinatorially possible inclusion has a geometric obstruction.}
\label{tab:candidates}
\end{table}

\end{theorem}

\begin{proof}
By Lemma~\ref{lem:reform}, we only have to find the indices $k\ge 2$ satisfying \eqref{eq:floor} and, for each of them, the ways of writing each remainder $r_j$ as a sum of $\mu_j$ weights of type $j$, while \eqref{eq:three} holds as well. Notice that $\mu_j\le r_j$, with $\mu_j=0$ if and only if $r_j=0$. Notice also that when $n_j$ is prime, all the weights of type $j$ are $1$, so $\mu_j=r_j$. The proof is a case analysis on the possible values of $n_1\le n_2$. In Cases 1, 2 and 4, a bound on \eqref{eq:floor} leaves only a few values of $k$. In Cases 3, 5 and 6, we divide $k$ by $\operatorname{lcm}(n_1,n_2)=3,4,6$, and then \eqref{eq:floor} determines $\lfloor k/n_3\rfloor$.

\smallskip\noindent\emph{Case 1: $n_1\ge 4$.}\par\noindent Since the left-hand side of \eqref{eq:floor} equals $k-1\ge 1$, some $\lfloor k/n_j\rfloor$ must be positive, so $k\ge n_j\ge n_1\ge 4$. On the other hand, \eqref{eq:floor} gives $k-1\le 3k/4$, so $k\le 4$, hence $k=4$. Moreover, each $\lfloor 4/n_j\rfloor\le 1$ and \eqref{eq:floor} forces $\lfloor 4/n_j\rfloor=1$ for all $j$, that is, $n_1=n_2=n_3=4$. But then $r_1=r_2=r_3=0$, so there are no cone points in $S_1$, against \eqref{eq:three}.

\smallskip\noindent\emph{Case 2: $n_1=3<n_2$.}\par\noindent First, $k-1\le k/3+k/4+k/4$ by \eqref{eq:floor}, so $k\le 6$, and $k\ge n_1=3$ as in Case~1, so $k\in\{3,4,5,6\}$. Moreover, \eqref{eq:floor} gives $k-1\le\lfloor k/3\rfloor+2\lfloor k/4\rfloor$, which fails for $k=3,5,6$. For $k=4$, \eqref{eq:floor} holds only if $n_2=n_3=4$, but then $r_1=1$, $r_2=r_3=0$ and there is only room for one cone point in $S_1$, which contradicts \eqref{eq:three} again.

\smallskip\noindent\emph{Case 3: $n_1=n_2=3$.}\par\noindent
Write $k=3q+r$ with $0\le r\le 2$. Then $r_1=r_2=r$. Since 3 is prime, $\mu_1=\mu_2=r$, therefore $r\le 1$ by \eqref{eq:three}. By \eqref{eq:floor}, $\lfloor k/n_3\rfloor=q+r-1$, that is, $k=n_3(q+r-1)+r_3$. Depending on the value of $r$:
\begin{itemize}
\item If $r=1$, then $\mu_3=1$, so $r_3\ge 1$. Now, $3q+1=k=n_3q+r_3$ gives $(n_3-3)q=1-r_3\le 0$, and $n_3\ge 4$ (by hyperbolicity) forces $q=0$, that is, $k=1$, impossible.
\item If $r=0$, then $\mu_3=3$, so $r_3\ge 3$. From $3q=n_3(q-1)+r_3$ we get $(n_3-3)(q-1)=3-r_3\le 0$. Since $n_3\ge 4$, it follows that $q\le 1$. But $q=0$ would give $k=0$, hence necessarily $q=1$, $k=3$ and $r_3=3$. Since $\mu_3=3$, the remainder $r_3$ splits into three weights $1$, giving the signature $(n_3,n_3,n_3)$. This is the family B.
\end{itemize}

\smallskip\noindent\emph{Case 4: $n_1=2$, $n_2\ge 5$.}\par\noindent Here $\mu_1=r_1\in\{0,1\}$ and $\lfloor k/2\rfloor=(k-r_1)/2$, so \eqref{eq:floor} reads
$$\frac{k-r_2}{n_2}+\frac{k-r_3}{n_3}=\frac{k+r_1}{2}-1$$
which, since $n_3\ge n_2\ge 5$ and $r_2+r_3\ge\mu_2+\mu_3=3-\mu_1=3-r_1$, gives $(k+r_1)/2-1\le(2k-3+r_1)/5$, that is, $k\le 4-3r_1$. Then $r_1=0$ and $k$ is even, so $k\in\{2,4\}$. For $k=4$, since $n_2,n_3\ge 5$, \eqref{eq:floor} reads $\lfloor 4/2\rfloor=3$, which is a contradiction. For $k=2$, $r_2=r_3=2$, so $\mu_2,\mu_3\ge 1$ and $\mu_2+\mu_3=3$. Thus, the three cone points are two of weight $1$ at one of the types $2,3$ and one of weight $2$ at the other, which requires the corresponding period to be even: $(a,b,c)=(n_2,n_2,n_3/2)$ or $(n_3,n_3,n_2/2)$. This is the family M.

\smallskip\noindent\emph{Case 5: $n_1=2$, $n_2=4$.}\par\noindent
Write $k=4q+r$ with $0\le r\le 3$, then $r_1\equiv r\pmod2$, $r_2=r$ and $\mu_1=r_1$. Substituting in \eqref{eq:floor}:
$$\lfloor k/n_3\rfloor=k-1-\lfloor k/2\rfloor-\lfloor k/4\rfloor=q+r-1-\lfloor r/2\rfloor=q+\varepsilon$$
with $\varepsilon=r-\lfloor r/2\rfloor-1$. Therefore, $4q+r=k=n_3(q+\varepsilon)+r_3$ by (C2) and it gives
\begin{equation}
    q\leq (n_3-4)q=r-n_3\varepsilon-r_3,
    \label{eq:case5}
\end{equation}
where we have used that $n_3\geq 5$ by hyperbolicity. Depending on the value of $r$:

\begin{itemize}
    \item $r=0$: Then, $\varepsilon=-1$ and $r_1=r_2=0$, so $\mu_1=\mu_2=0$. By \eqref{eq:three}, $r_3\geq \mu_3=3$ and \eqref{eq:case5} implies $(n_3-4)(q-1)=(n_3-r_3)-(n_3-4)= 4-r_3\leq 1$, and then $q\in\{1,2\}$. For $q=1$, $k=4$ and $r_3=4$. As $\mu_3=3$, there are three cone points of type $3$ and their weights must be $1,1,2$, giving the signature $(t,2t,2t)$ with $2t=n_3$, which is MM.
     For $q=2$, \eqref{eq:case5} reads $2(n_3-4)=n_3-r_3$, hence $n_3=8-r_3$, and therefore  $r_3=3$ and $n_3=5$. There are three cone points of type $3$, all of weight one, giving the signature $(5,5,5)$, which is X$_4$.
    \item $r=1$: Then, $\varepsilon=0$ and $r_1=r_2=1$, so $\mu_1=\mu_2=1$ and $r_3\geq \mu_3=1$ by \eqref{eq:three}. Now, \eqref{eq:case5} reads $q\leq 1-r_3\leq 0$, which forces $q=0$ and $k=1$, impossible.
    \item $r=2$: Then, $\varepsilon=0$, $r_1=0$ so $\mu_1=0$, and $\mu_2\leq r_2=2$. Moreover, \eqref{eq:case5} reads $q\leq 2-r_3$. 
     If $\mu_2=1$, there is one cone point of type $2$, of weight $2$, so $r_3\ge\mu_3=2$ and
$q\le 0$, and hence $q=0$ and $k=2$. In fact $r_3=2$, so there are two cone points of type $3$,
of weight $1$, giving the signature $(2,n_3,n_3)$, which is M. Similarly, if $\mu_2=2$
there are two cone points of type $2$ and  weight $1$, and $r_3\ge\mu_3=1$. Now $q\le 1$. If
$q=0$, $k=2$ and $r_3=2$ is the weight of a single cone point, giving the signature
$(4,4,n_3/2)$, which is M again. For $q=1$, $k=6$ and $n_3\le 5$ by \eqref{eq:case5},
forcing $n_3=5$ and $r_3=1$. This gives the signature $(4,4,5)$, which is R$_5$.
    \item $r=3$: Then, $\varepsilon=1$, $r_1=1$ and $r_2=3$, so $\mu_1=1$ and $1\leq \mu_2\leq 2$. Since the weight of the cone points of type 2 must be 1 or 2, $\mu_2=2$ and $\mu_3=0$. Consequently, $r_3=0$ and \eqref{eq:case5} reads $q\leq 3-n_3<0$, which is impossible.
\end{itemize}

\smallskip\noindent\emph{Case 6: $n_1=2$, $n_2=3$.}\par\noindent Write $k=6q+r$ with $0\le r\le 5$. Since $2$ and $3$ are prime, $\mu_1=r_1\equiv r\pmod2$ and $\mu_2=r_2\equiv r\pmod3$, hence $\mu_3=3-r_1-r_2$ by \eqref{eq:three}. Substituting in \eqref{eq:floor}:
$$\lfloor k/n_3\rfloor=k-1-\lfloor k/2\rfloor-\lfloor k/3\rfloor=q+r-1-\lfloor r/2\rfloor-\lfloor r/3\rfloor=q+\varepsilon$$
with $\varepsilon=r-\lfloor r/2\rfloor-\lfloor r/3\rfloor-1$. Therefore, $6q+r=k=n_3(q+\varepsilon)+r_3$ by (C2) and this gives
\begin{equation}
    q\leq (n_3-6)q=r-n_3\varepsilon-r_3,
    \label{eq:case6}
\end{equation}
where we have used that $n_3\geq 7$ by hyperbolicity. Depending on the value of $r$:

\begin{itemize}
    \item $r=0$: Then, $\varepsilon=-1$ and $r_1=r_2=0$, so $\mu_1=\mu_2=0$ and $\mu_3=3$. Particularly, $r_3\geq 3$ and \eqref{eq:case6} implies $(n_3-6)(q-1)=(n_3-r_3)-(n_3-6)=6-r_3\leq 3$, so $1\leq q\leq 4$.

    \begin{itemize}
        \item If $q=1$, $k=6$, and $r_3=6$ admits different possibilities for the weights, as $\mu_3=3$: $(1,1,4)$, $(1,2,3)$ and $(2,2,2)$. The corresponding signatures are $(t,4t,4t)$ for $n_3=4t$, $(2t,3t,6t)$ for $n_3=6t$ and $(t,t,t)$ for $n_3=2t$ respectively. They are MT, X$_2$ and BM.
        \item  If $q=2$, $k=12$ and now \eqref{eq:case6} reads $2(n_3-6)=n_3-r_3\leq n_3-3$, so $n_3\in\{7,8,9\}$. For $n_3=7$, $r_3=5\neq 3=\mu_3$, which is a contradiction since $7$ is prime. For $n_3=8$, $r_3=4$ and the only possibility for the weights is $(1,1,2)$. This gives the signature $(4,8,8)$, which is MMT. For $n_3=9$, $r_3=3$ and the only possibility for the weights is $(1,1,1)$. This gives the signature $(9,9,9)$, which is BT$_2$. 
        \item If $q=3$, $k=18$ and \eqref{eq:case6} reads $3(n_3-6)= n_3-r_3\leq n_3-3$. This gives $n_3\leq 15/2$, that is, $n_3=7$ but $r_3=4\neq 3=\mu_3$, which is again impossible.
        \item If $q=4$, $k=24$ and $4(n_3-6)= n_3-r_3\leq n_3-3$, so $n_3=7$ and $r_3=3$. The only possible option for the weights is $(1,1,1)$, giving the signature $(7,7,7)$, which is BR$_7$.
    \end{itemize}
    \item $r=1$: Then, $\varepsilon=0$ and $r_1=r_2=1$, so $\mu_1=\mu_2=\mu_3=1$. In particular, $r_3\geq 1$ and \eqref{eq:case6} reads $q\leq 1-r_3\leq 0$, forcing $k=1$, a contradiction.
    \item $r=2$: Then, $\varepsilon=0$, $\mu_1=r_1=0$ and $\mu_2=r_2=2$, so $\mu_3=1$. Particularly, $r_3\geq 1$ and \eqref{eq:case6} reads $q\leq 2-r_3\leq 1$. If $q=0$, $k=2$ and $r_3=2$ for a single weight of type $3$, giving the signature $(3,3,n_3/2)$, which is M. If $q=1$, $k=8$ and $n_3-6=2-r_3\leq 1$, so $n_3=7$, giving the signature $(3,3,7)$, which is R$_7$. 
    \item $r=3$: Then, $\varepsilon=0$, $\mu_1=r_1=1$ and $\mu_2=r_2=0$ so $\mu_3=2$. In particular, $r_3\geq 2$ and \eqref{eq:case6} reads $q\leq 3-r_3\leq 1$. If $q=0$, $k=3$ and $r_3=3$ for two weights of type $3$, which must be $(1,2)$. Therefore, the only possible signature is $(2,t,2t)$ with $2t=n_3$, which is T$_1$. If $q=1$, $k=9$ and $n_3-6=3-r_3\leq 1$ forces $n_3=7$, so $r_3=2$ and the two weights of type $3$ must be $(1,1)$, giving the signature $(2,7,7)$, which is R$_2$.
   \item $r=4$: Then, $\varepsilon=0$, $\mu_1=r_1=0$ and $\mu_2=r_2=1$, so $\mu_3=2$. Particularly, $r_3\geq 2$ and \eqref{eq:case6} reads $q\leq 4-r_3\leq  2$. For $q=0$, $k=4$ and $r_3=4$, which splits in two weights $(1,3)$ or $(2,2)$, giving the signatures $(3,t,3t)$ with $n_3=3t$ and $(3,t,t)$ with $n_3=2t$. These are T$_2$ and X$_1$. For $q=1$, $k=10$ and $n_3-6=4-r_3\leq 2$, which gives $n_3\in\{7,8\}$. If $n_3=7$, then $r_3=3\neq 2=\mu_3$, but they should agree since $7$ is prime. If $n_3=8$, $r_3=2$ and the two weights of type $3$ are $(1,1)$, giving the signature $(3,8,8)$, which determines R$_3$. For $q=2$, $k=16$ and $2(n_3-6)=4-r_3\leq 2$ gives $n_3=7$, forcing $r_3=2$, so the weights of type $3$ are $(1,1)$ and the signature is $(3,7,7)$. This is X$_3$.
    \item $r=5$: Then, $\mu_1=r_1=1$ and $\mu_2=r_2=2$, so $\mu_3=0$. This defines the signature $(2,3,3)$, which is not hyperbolic.
\end{itemize}

Collecting the cases, we obtain exactly the entries of Table~\ref{tab:candidates}, which are admissible pairs by Lemma~\ref{lem:reform}. The parameter ranges are those for which the outer signature is hyperbolic, the inner one being then hyperbolic by Lemma~\ref{lem:reform}.
\end{proof}

The families of Table~\ref{tab:candidates} are exactly the admissible pairs with $N_3=\lfloor k/n_3\rfloor=0$, that is, $k<n_3$. Their index is at most $6$, and $n_3$ is unbounded. The isolated pairs are those with $N_3\ge 1$, that is, $k\ge   n_3$, and, for them, $n_3\le 9$. The same dichotomy appears for tiled polygons in~\cite[Props.~3.4, 3.5]{BHMM2000}.

\section{The vertex criterion}
\label{sec:crit}

From now on, $d(\cdot,\cdot)$ will denote the hyperbolic distance. For any hyperbolic
triangle with angles $\alpha,\beta,\gamma$ and opposite sides
$\lambda_\alpha,\lambda_\beta,\lambda_\gamma$,
recall two well-known formulas of hyperbolic trigonometry:
\begin{equation}
\label{eq:cos}
  \cosh\lambda_\alpha=\frac{\cos\alpha+\cos\beta\cos\gamma}{\sin\beta\sin\gamma},
  \qquad
  \cosh\lambda_\alpha=\cosh\lambda_\beta\cosh\lambda_\gamma-\sinh\lambda_\beta\sinh\lambda_\gamma\cos\alpha .
\end{equation}

In particular, a hyperbolic triangle is uniquely determined, up to isometry, by the lengths of the three sides or by the three angles.

\begin{proposition}[Vertex criterion]
\label{prop:crit}
$\Dp{a}{b}{c}\subset\Dp{n_1}{n_2}{n_3}$ if and only if three vertices of the tessellation $\Tes$ determined by the outer group describe a triangle with angles $\pi/a,\pi/b,\pi/c$, and for $x\in\{a,b,c\}$ the period of the vertex with angle $\pi/x$ is divisible by $x$. 
\end{proposition}

\begin{proof}
    The rotations through $2\pi/a,2\pi/b,2\pi/c$ about the vertices of a hyperbolic triangle $T_1$ with angles $\pi/a,\pi/b,\pi/c$ generate a group in the conjugacy class of $\Delta(a,b,c)$. By Proposition \autoref{prop:elliptic}, the three rotations lie in $\Delta(n_1,n_2,n_3)$ if and only if the vertices of $T_1$ are as stated.
\end{proof}

\begin{definition}[Distance sets]\label{def:distsets}
For types $s,s'\in\{1,2,3\}$, we denote by $\mathcal D_{s,s'}$ the set of distances between vertices of $\mathcal T$ of types $s$ and $s'$, which is a discrete subset of $(0,\infty)$.
\end{definition}

Since a hyperbolic triangle is totally determined by its sides, Proposition \ref{prop:crit} turns the actual existence of an inclusion of triangle groups realizing an admissible pair into a metric question. An inclusion is confirmed by exhibiting three vertices of the required types at the right mutual distances, and disproved by showing that, for any assignment satisfying Proposition \autoref{prop:arith}, no such triplet of vertices exists. Comparing with other approaches in the literature, note that we do not require the sides of $T_1$ to lie on mirrors of $\mathcal T$ (the geodesics determined by the edges of the tessellation). Recall that $T_1$ is a union of tiles if and only if its sides lie on mirrors or, equivalently, if the inclusion extends to the extended triangle groups~\cite[Lemma~2.6]{BHMM2000}. We call these inclusions \emph{divisible}. Our approach treats divisible and non-divisible inclusions alike, and existence and non-existence become two sides of the same question about distance sets.

\begin{remark}[$\{m,q\}$-tessellations] \label{rem:mq}

All the admissible pairs in Theorem \ref{thm:enum}, with the only exception of B, have $n_1=2$. For $\Dp{2}{q}{m}$, $\Tes$ is the barycentric subdivision of the so-called $\{m,q\}$-\emph{regular tessellation}, consisting of regular $m$-gons of angle $2\pi/q$. The vertices of type $3$ (period $m$) are the centers of the polygons, those of type $2$ (period $q$) are their vertices, and those of type $1$ (period $2$) are the midpoints of the edges. The formulas  \eqref{eq:cos} applied to a triangle with one vertex of each kind and smallest size possible give 
\begin{equation}
\label{eq:Rre}
  \cosh R=\cot\tfrac\pi q\cot\tfrac\pi m,\qquad
  \cosh r=\frac{\cos(\pi/q)}{\sin(\pi/m)},\qquad
  \cosh\tfrac e2=\frac{\cos(\pi/m)}{\sin(\pi/q)},
\end{equation}
 where $R$, $r$ and $e$ denote the circumradius, the inradius and the length of an edge of the regular $m$-gon of angle $2\pi/q$. Two polygons sharing an edge have their centers at distance $2r$. 
\end{remark}

\section{The fourteen inclusions}
\label{sec:exist}

\begin{figure}[t]
\centering
\includegraphics{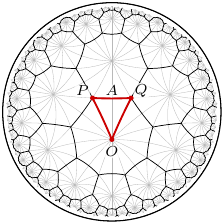}\hfill\includegraphics{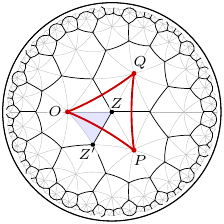}\hfill\includegraphics{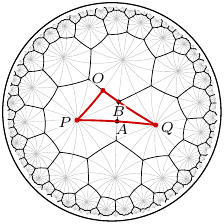}\hfill\includegraphics{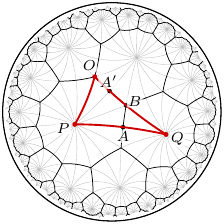}\\[4pt]
\includegraphics{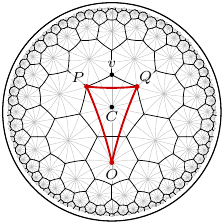}\hfill\includegraphics{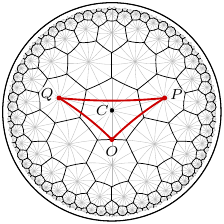}\hfill\includegraphics{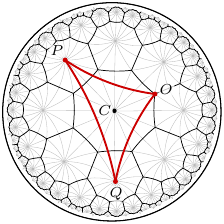}\hfill\includegraphics{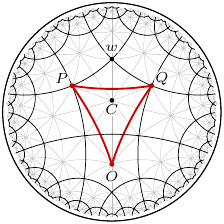}
\caption{ \textbf{Top}: M ($\Delta(3,3,4)\subset\Delta(2,3,8)$, $k=2$), B ($\Delta(4,4,4)\subset\Delta(3,3,4)$, $k=3$), T$_1$ ($\Delta(2,4,8)\subset\Delta(2,3,8)$, $k=3$), T$_2$ ($\Delta(3,3,9)\subset\Delta(2,3,9)$, $k=4$). \textbf{Bottom}: the rigid cases R$_7$ and R$_2$ (in $\{7,3\}$), R$_3$ (in $\{8,3\}$) and R$_5$ (in $\{5,4\}$). In each case the red triangle is $T_1=OPQ$. The edges of the polygons of $\{m,q\}$ are drawn in black and the other tile edges in gray.
Labels $A$, $B$, $C$ (with primes) mark edge midpoints, polygon vertices and polygon centers,
respectively. In B, the shaded triangle $ZZ'O$ is a tile. Only M, T$_1$, T$_2$ are unions of tiles.}
\label{fig:exist}
\end{figure}

We now certify the eight basic inclusions listed in Section \ref{sec:intro}  by means of Proposition \ref{prop:crit}. By Theorem \ref{thm:enum} they correspond to admissible pairs, so the period of each vertex of the required triangle divides the period of its type. In each case, we exhibit three vertices $O$, $P$, $Q$ of $\mathcal T$ that form a triangle $T_1=OPQ$ with the correct angles. These triangles are drawn in Figure \ref{fig:exist} for particular values of the parameters. The six remaining inclusions are compositions of basic ones.

\subsection{The basic families}
 The particular construction for each of the four families is the following:
 
\textbf{M ($\Delta(s,s,t)\subset\Delta(2,s,2t)$, index 2).-} Here $\mathcal T$ is the barycentric subdivision of $\{2t,s\}$. Let $O$ be the center of a $2t$-gon, $A$ the midpoint of one of its edges and $P$, $Q$ the endpoints of that edge. The two tiles that share the segment $OA$ form the triangle $OPQ$, with angles $\pi/t$ at $O$ and $\pi/s$ at $P$ and $Q$, which is a fundamental domain of $\Delta^{\pm}(s,s,t)$.

\textbf{B ($\Delta(t,t,t)\subset\Delta(3,3,t)$, index 3).-} Let $OPQ$ be an equilateral triangle with angles $\pi/t$, which is a fundamental domain of $\Delta^{\pm}(t,t,t)$. Let $Z$ be its barycenter and $Z'$ the reflection of $Z$ in the side $OP$. The triangle $ZZ'O$ has angles $\pi/3$, $\pi/3$ and $\pi/t$, so it is a tile of the tessellation determined by $\Delta(3,3,t)$. The vertices $P$ and $Q$ are also vertices of this tessellation, since the rotations through $\pm2\pi/3$ about $Z$ map $O$ to them.

\textbf{T$_1$ ($\Delta(2,t,2t)\subset\Delta(2,3,2t)$, index 3).-} Here $\mathcal T$ is the barycentric subdivision of $\{2t,3\}$. Three consecutive tiles around a vertex $B$ of the $2t$-gons form a triangle $OPQ$, where $O$ is an edge midpoint and $P$, $Q$ are centers. Its angles are $\pi/2$ at $O$, $\pi/t$ at $P$ and $\pi/2t$ at $Q$ (the point $B$ lies on $OQ$ and an edge midpoint $A$ on $PQ$). It is a fundamental domain of $\Delta^{\pm}(2,t,2t)$.

\textbf{T$_2$ ($\Delta(3,t,3t)\subset\Delta(2,3,3t)$, index 4).-} Here $\mathcal T$ is the barycentric subdivision of $\{3t,3\}$. Three consecutive tiles around the center $P$ of a $3t$-gon, starting at a vertex $O$ of the polygon, form a quadrilateral $POBA$. Here $B$ is the next vertex of the polygon, $A$ is the midpoint of the following edge, and the midpoint $A'$ of $OB$ lies on the side $OB$. Its angles are $\pi/t$ at $P$, $\pi/3$ at $O$, $2\pi/3$ at $B$ and $\pi/2$ at $A$. Let $Q$ be the reflection of $P$ in the edge through $B$ and $A$, that is, the center of the adjacent $3t$-gon. The triangle $ABQ$ is a tile, and adding it to the quadrilateral gives the triangle $OPQ$, with angles $\pi/3$ at $O$, $\pi/t$ at $P$ and $\pi/3t$ at $Q$, which is a fundamental domain of $\Delta^{\pm}(3,t,3t)$.
 
\subsection{The rigid cases}

In each of these four cases $T_1$ is isosceles, and we write $T_1=OPQ$, where $O$ is the apex, that is, the vertex whose angle differs from the other two, and $P$, $Q$ are the remaining vertices. The types required at the vertices are determined by divisibility. Let $s$ be the type required at $O$ and $s'$ the one required at $P$ and $Q$. We first compute the side lengths of $T_1$ from its angles by \eqref{eq:cos}, and we denote them by $d(O,P)=d(O,Q)$ and $d(P,Q)$. By Proposition~\ref{prop:crit}, the inclusion holds if and only if there are vertices $O$, $P$, $Q$ of $\mathcal T$, of types $s$, $s'$, $s'$, at these mutual distances. In particular,
$$
d(O,P)\in\mathcal D_{s,s'},\qquad d(P,Q)\in\mathcal D_{s',s'},
$$
where $\mathcal D_{s,s'}$ is as in Definition~\ref{def:distsets}.

To find such vertices, put $O$ at a vertex of type $s$. If $\lambda$ denotes the length of the sides $OP$ and $OQ$ of $T_1$, then $P$ and $Q$ must lie on the circle of radius $\lambda$ about $O$, which contains finitely many vertices of $\mathcal T$, and we have to look among them for a pair of type $s'$ at the distance prescribed by the third side of $T_1$. In each case below, $P$ and $Q$ are symmetric in a mirror through $O$, so  $d(O,Q)=d(O,P)$, and we check the two distances in an auxiliary triangle with a vertex at the center $C$ of some polygon of the tessellation $\{m,q\}$ of Remark~\ref{rem:mq}, where $\Delta(2,q,m)$ is the outer group. All come down to an algebraic identity satisfied by $\cos\frac\pi7$, $\tan\frac\pi8$ or $\cos\frac\pi5$ (see Remark~\ref{rem:coinc}). We write $\kappa=\cos\frac\pi7$, $\eta=\cos\frac\pi8$, $\sigma=\cos\frac\pi5$, and $\kappa'$, $\eta'$, $\sigma'$ for the corresponding sines.

\

The inclusions R$_7$ and R$_2$ lie in $\Delta(2,3,7)$, whose tessellation is the barycentric subdivision of $\{7,3\}$. If $R$, $r$ and $e$ denote the circumradius, the inradius and the edge length of these heptagons, \eqref{eq:Rre} gives
\begin{equation}\label{eq:case73}
\cosh R=\frac{\kappa}{\sqrt3\,\kappa'},\qquad \cosh r=\frac{1}{2\kappa'},\qquad \cosh\frac e2=\frac{2\kappa}{\sqrt3}.
\end{equation}
Both computations use that $\kappa$ is a root of $8x^3-4x^2-4x+1$, since $\cos7\theta+1=(x+1)(8x^3-4x^2-4x+1)^2$ for $x=\cos\theta$. In other words,
\begin{equation}\label{eq:coinc7}
8\kappa^3=4\kappa^2+4\kappa-1.
\end{equation}

\textbf{R$_7$ ($\Delta(3,3,7)\subset\Delta(2,3,7)$, index $8$).-} The triangle $T_1=OPQ$ has angle $\pi/7$ at $O$ and $\pi/3$ at $P$ and $Q$, so by \eqref{eq:cos}
$$\cosh d(O,P)=\frac{\kappa+1}{\sqrt3\,\kappa'}, \quad \quad \cosh d(P,Q)=\frac{4\kappa+1}{3}.$$

Let $\mathcal H$ be a heptagon of the $\{7,3\}$-tessellation with center $C$, denote by $O$ the center of an adjacent heptagon, $v$ the vertex of $\mathcal H$ opposite to the common edge, and $P$, $Q$ the vertices of $\mathcal H$ adjacent to $v$. Then, $O$, $P$, $Q$ are vertices of the tessellation $\mathcal{T}$ with periods $(7,3,3)$. The auxiliary triangle $PQv$ has angle $2\pi/3$ at $v$ and $d(v,P)=d(v,Q)=e$, so by \eqref{eq:cos}, \eqref{eq:case73} and \eqref{eq:coinc7}, used twice,
\begin{align*}
\cosh d(P,Q)&=\cosh^2e-\sinh^2e\cos\tfrac{2\pi}{3}=\tfrac32\Bigl(2\cosh^2\tfrac e2-1\Bigr)^2-\tfrac12=\frac{32\kappa^4-24\kappa^2+3}{3}\\
&=\frac{16\kappa^3-8\kappa^2-4\kappa+3}{3}=\frac{4\kappa+1}{3}.
\end{align*}
The auxiliary triangle $OCP$ has $d(O,C)=2r$, $d(C,P)=R$ and angle
$\pi-\frac{2\pi}{7}=\frac{5\pi}{7}$ at $C$, since the direction from $C$ to $v$ is opposite to
that of $O$, and $P$ is one vertex away from $v$. From \eqref{eq:case73}, $\cosh2r=\frac{2\kappa^2-1}{2\kappa'^2}$, $\sinh2r\sinh R=\frac{4\kappa^2-3}{2\sqrt3\,\kappa'^3}$, and $\cos({5\pi}/{7})=1-2\kappa^2$. Hence
\begin{align*}
\cosh d(O,P)&=\cosh2r\cosh R-\sinh2r\sinh R\cos\tfrac{5\pi}{7}=\frac{(2\kappa^2-1)\kappa+(4\kappa^2-3)(2\kappa^2-1)}{2\sqrt3\,\kappa'^3}\\
&=\frac{(2\kappa^2-1)(4\kappa-3)(\kappa+1)}{2\sqrt3\,\kappa'^3}=\frac{(1-\kappa^2)(\kappa+1)}{\sqrt3\,\kappa'^3}=\frac{\kappa+1}{\sqrt3\,\kappa'},
\end{align*}
where the third equality follows from $(2\kappa^2-1)(4\kappa-3)=2(1-\kappa^2)$ due to \eqref{eq:coinc7}.

 \textbf{R$_2$ ($\Delta(2,7,7)\subset\Delta(2,3,7)$, index $9$).-} The triangle $T_1=OPQ$ has angle $\pi/2$ at $O$ and $\pi/7$ at $P$ and $Q$, so by \eqref{eq:cos}
$$
\cosh d(O,P)=\frac{\kappa}{\kappa'},\quad \quad \cosh d(P,Q)=\frac{\kappa^2}{\kappa'^2}.
$$

Let $\mathcal H$ be a heptagon of the $\{7,3\}$-tessellation with center $C$ and edges $E_1,\dots,E_7$ in cyclic order, $O$ the midpoint of $E_1$, and $P$, $Q$ the centers of the heptagons that meet $\mathcal H$ along $E_3$ and $E_6$. Then, $O$, $P$, $Q$ are vertices of the tessellation $\mathcal{T}$ with periods $(2,7,7)$. The auxiliary triangle $OCP$ has $d(O,C)=r$, $d(C,P)=2r$ and angle $4\pi/7$ at $C$.  From \eqref{eq:case73}, we deduce $\cosh r\cosh2r=\frac{1-2\kappa'^2}{4\kappa'^3}$, $\sinh r\sinh2r=\frac{1-4\kappa'^2}{4\kappa'^3}$, and $\cos(4\pi/{7})=1-8\kappa^2\kappa'^2$. Hence, using \eqref{eq:coinc7} twice,
\begin{align*}
\cosh d(O,P)&=\cosh r\cosh2r-\sinh r\sinh2r\cos\tfrac{4\pi}{7}=\frac{1-2\kappa'^2-(1-4\kappa'^2)(1-8\kappa^2\kappa'^2)}{4\kappa'^3}\\
&=\frac{1+4\kappa^2-16\kappa^2\kappa'^2}{2\kappa'}=\frac{16\kappa^4-12\kappa^2+1}{2\kappa'}=\frac{8\kappa^3-4\kappa^2-2\kappa+1}{2\kappa'}=\frac{\kappa}{\kappa'}.
\end{align*} 
The auxiliary triangle $PCQ$ has $d(C,P)=d(C,Q)=2r$ and angle $6\pi/7$ at $C$, and
$\cos(6\pi/7)=-\kappa$. Hence, by \eqref{eq:coinc7},
\begin{align*}
\cosh d(P,Q)&=\cosh^22r-\sinh^22r\cos\tfrac{6\pi}{7}=(1+\kappa)\cosh^22r-\kappa=\frac{(\kappa+1)(4\kappa^3-4\kappa+1)}{4\kappa'^4}\\
&=\frac{(\kappa+1)(4\kappa^2-4\kappa^3)}{4\kappa'^4}=\frac{4\kappa^2(1-\kappa^2)}{4\kappa'^4}=\frac{\kappa^2}{\kappa'^2}.
\end{align*}

\

 The inclusion R$_3$ lies in $\Delta(2,3,8)$, whose tessellation is the barycentric subdivision of $\{8,3\}$. If $R$, $r$ and $e$ denote the circumradius, the inradius and the edge length of these octagons, \eqref{eq:Rre} gives
\begin{equation}\label{eq:case83}
\cosh R=\frac{\eta}{\sqrt3\,\eta'},\qquad \cosh r=\frac{1}{2\eta'},\qquad \cosh\frac e2=\frac{2\eta}{\sqrt3}.
\end{equation} 
Recall here that $2\eta^2-1=\cos\frac\pi4=\frac{\sqrt2}{2}$, so $\eta^2=\frac{2+\sqrt2}{4}$ and $\eta'^2=\frac{2-\sqrt2}{4}$. The computation uses the identity
\begin{equation}\label{eq:coinc8}
\frac{\eta'}{\eta}=\tan\frac\pi8=\sqrt2-1.
\end{equation}

\textbf{R$_3$ ($\Delta(3,8,8)\subset\Delta(2,3,8)$, index $10$).-} The triangle $T_1=OPQ$ has angle $\pi/3$ at $O$ and $\pi/8$ at $P$ and $Q$, so by \eqref{eq:cos}
$$\cosh d(O,P)=\frac{\sqrt3\,\eta}{\eta'},\quad \quad
\cosh d(P,Q)=\frac{4+\sqrt2}{2-\sqrt2}=5+3\sqrt2.$$ 

Let $O$ be a vertex of an octagon $\mathcal{O}$ of the $\{8,3\}$-tessellation with center $C$, and $P$, $Q$ the centers of the octagons adjacent to $\mathcal{O}$ across the third edges from $O$ in either direction. Then, $O$, $P$, $Q$ are vertices of the tessellation $\mathcal{T}$ with periods $(3,8,8)$. The auxiliary triangle $OCP$ has $d(O,C)=R$, $d(C,P)=2r$ and angle $5\pi/8$ at $C$. From \eqref{eq:case83}, $\cosh2r=\frac{2\eta^2-1}{2\eta'^2}$, $\sinh R\sinh2r=\frac{4\eta^2-3}{2\sqrt3\,\eta'^3}=\frac{\sqrt2-1}{2\sqrt3\,\eta'^3}$, and $\cos\frac{5\pi}{8}=-\eta'$. Hence
\begin{align*}
    \cosh d(O,P)&=\cosh R\cosh2r-\sinh R\sinh2r\cos\tfrac{5\pi}{8}=\frac{\frac{\sqrt2}{2}\,\eta+(\sqrt2-1)\,\eta'}{2\sqrt3\,\eta'^3}=\frac{(3-3\sqrt{2}/2)\eta}{2\sqrt3\,\eta'^3}\\
    &=\frac{6\eta\eta'^2}{2\sqrt 3\eta'^3}=\frac{\sqrt 3\eta}{\eta'}
\end{align*}
where the third equality uses $(\sqrt2-1)\eta'=(3-2\sqrt2)\eta$, which follows from
\eqref{eq:coinc8}, and the fourth uses $2\eta'^2=1-\cos\frac\pi4=1-\frac{\sqrt2}{2}$. On the other hand, the auxiliary triangle $PCQ$ has $d(C,P)=d(C,Q)=2r$ and its angle at $C$ is ${3\pi}/{4}$. Since $\cosh^22r=\frac{1}{8\eta'^4}$ and $\eta'^4=\frac{6-4\sqrt2}{16}$,
\begin{align*}
    \cosh d(P,Q)&=\cosh^22r-\sinh^22r\cos\tfrac{3\pi}{4}=\left(1+\tfrac{\sqrt2}{2}\right)\cosh^22r-\frac{\sqrt2}{2}=\frac{2+\sqrt2}{16\eta'^4}-\frac{\sqrt2}{2}\\&=\frac{2+\sqrt2}{6-4\sqrt2}-\frac{\sqrt 2}{2}=5+3\sqrt2.
\end{align*}

The inclusion R$_5$ lies in $\Delta(2,4,5)$, whose tessellation is the barycentric subdivision of $\{5,4\}$. If $R$, $r$ and $e$ denote the circumradius, the inradius and the edge length of these pentagons, \eqref{eq:Rre} gives
\begin{equation}\label{eq:case54}
\cosh R=\frac{\sigma}{\sigma'},\qquad \cosh r=\frac{1}{\sqrt2\,\sigma'},\qquad \cosh\frac e2=\sqrt2\,\sigma.
\end{equation}  
The computation uses the identity
\begin{equation}\label{eq:coinc5}
4\sigma^2=2\sigma+1,
\end{equation}
which follows from $\cos\frac{3\pi}{5}=-\cos\frac{2\pi}{5}$, that is, $4\sigma^3-3\sigma=-(2\sigma^2-1)$, or $(\sigma+1)(4\sigma^2-2\sigma-1)=0$.

\textbf{R$_5$ ($\Delta(4,4,5)\subset\Delta(2,4,5)$, index $6$).-} The triangle $T_1=OPQ$ has angle $\pi/5$ at $O$ and $\pi/4$ at $P$ and $Q$, so by \eqref{eq:cos}
$$\cosh d(O,P)=\frac{1+\sigma}{\sigma'},\quad \quad
\cosh d(P,Q)=2\sigma+1.$$ 
Let $\mathcal P$ be a pentagon of the $\{5,4\}$-tessellation with center $C$, let $O$ be the center of an adjacent pentagon, $w$ the vertex of $\mathcal P$ opposite to the common edge, and $P$, $Q$ the vertices of $\mathcal P$ adjacent to $w$.  Then, $O$, $P$, $Q$ are vertices of the tessellation $\mathcal{T}$ with periods $(5,4,4)$. The auxiliary triangle $PQw$ has a right angle at $w$ and $d(w,P)=d(w,Q)=e$. By \eqref{eq:case54} and \eqref{eq:coinc5}, $\cosh e=2\cosh^2\frac e2-1=4\sigma^2-1=2\sigma$, so
$$\cosh d(P,Q)=\cosh^2e=4\sigma^2=2\sigma+1.$$
The auxiliary triangle $OCP$ has $d(O,C)=2r$, $d(C,P)=R$ and angle
$\pi-\frac{2\pi}{5}=\frac{3\pi}{5}$ at $C$, since the direction from $C$ to $w$ is opposite to
that of $O$, and $P$ is one vertex away from $w$. From \eqref{eq:case54}, $\cosh2r=\frac{\sigma^2}{\sigma'^2}$, $\sinh R\sinh2r=\frac{2\sigma^2-1}{\sigma'^3}$, and $\cos\frac{3\pi}{5}=1-2\sigma^2$. Hence
$$\cosh d(O,P)\!=\!\cosh2r\cosh R-\sinh2r\sinh R\cos\tfrac{3\pi}{5}=\frac{\sigma^3+(2\sigma^2-1)^2}{\sigma'^3}
=\frac{(1+\sigma)(1-\sigma^2)}{\sigma'^3}=\frac{1+\sigma}{\sigma'}$$
where the third equality holds because the difference of the numerators is $\sigma(\sigma+1)(4\sigma^2-2\sigma-1)$, which vanishes by \eqref{eq:coinc5}.

\begin{remark}[The coincidences]\label{rem:coinc}
Each of the four verifications above reduces to a single algebraic identity: \eqref{eq:coinc7} for $\cos(\pi/7)$ in R$_7$ and in R$_2$, \eqref{eq:coinc8} for $\tan(\pi/8)$ in R$_3$, and \eqref{eq:coinc5} for $\cos(\pi/5)$ in R$_5$. These identities are what place the side lengths of $T_1$ in the distance sets of $\mathcal T$, and in this sense the rigid inclusions are coincidences. For the candidates X$_3$ and X$_4$ there is no such coincidence, and Section~\ref{sec:nonexist} shows that a required length falls into a gap of the distance set.
\end{remark}

The four rigid configurations already appear in~\cite[Fig.~2]{Girondo2003}, together with explicit words for the generators of the subgroup in~\cite[Table~1]{Girondo2003}. Here they are established by the computations above, which play the role of Singerman's permutations and of the Belyi functions of~\cite{Kitaev2003,Vidunas2005}.

\subsection{Compositions}
 The remaining inclusions collected in Table~\ref{tab:candidates} are compositions of the eight basic ones, the index being the product of the indices. We write M$(s,t)$, B$(t)$, T$_1(t)$, T$_2(t)$, MM$(t)$ for the members of the families with these parameters:
\begin{align*}
 \text{BM:}\ &\Dp ttt\subset\Dp33t\subset\Dp23{2t} &&(\text{B}(t), \text{ then M}(3,t)),\\
 \text{MM:}\ &\Dp{t}{2t}{2t}\subset\Dp{2}{2t}{2t}\subset\Dp24{2t} &&(\text{M}(2t,t), \text{ then M}(2t,2)),\\
 \text{MT:}\ &\Dp t{4t}{4t}\subset\Dp2{2t}{4t}\subset\Dp23{4t} &&(\text{M}(4t,t), \text{ then T}_1(2t)),\\
 \text{BR}_7\text{:}\ &\Dp777\subset\Dp337\subset\Dp237 &&(\text{B}(7), \text{ then R}_7),\\
 \text{MMT:}\ &\Dp488\subset\Dp248\subset\Dp238 &&(\text{MM}(4), \text{ then T}_1(4)),\\
 \text{BT}_2\text{:}\ &\Dp999\subset\Dp339\subset\Dp239 &&(\text{B}(9), \text{ then T}_2(3)).
\end{align*}

Notice that BM and BR$_7$ are divisible, although B and R$_7$ are not. Thus a composition of two non-divisible inclusions may be divisible.

\section{The four spurious candidates}
\label{sec:nonexist}

It remains to be shown that the four candidates of Table~\ref{tab:candidates} not treated in the previous section do not correspond to inclusions of triangle groups. Two of them are families, depending on a parameter $t$, and the other two are isolated:
\begin{align*}
\text{X}_1&:\ \Delta(3,t,t)\not\subset\Delta(2,3,2t)\quad(t\ge4), &
\text{X}_3&:\ \Delta(3,7,7)\not\subset\Delta(2,3,7),\\
\text{X}_2&:\ \Delta(2t,3t,6t)\not\subset\Delta(2,3,6t)\quad(t\ge2), & \text{X}_4&:\ \Delta(5,5,5)\not\subset\Delta(2,4,5).
\end{align*}

The index of $X_1, \ldots, X_4$ would be $k=4$, $6$, $16$ and $8$, respectively. In all cases, the outer group of the inclusion is some $\Dp2qm$, and the associated tessellation is the barycentric subdivision of $\{m,q\}$. By Proposition~\ref{prop:crit}, a vertex of $T_1$ with angle $\pi/n$ would lie at a vertex of $\mathcal T$ whose period is divisible by $n$, that is, at a center, a vertex or an edge midpoint of the $m$-gons. This determines the position that some vertex of $T_1$ would occupy, and this is enough to show that no triangle with angles such as those of $T_1$ can have all three vertices at such points. In particular, the determination of these vertices forces the existence of two centers of the $\{m,q\}$-tessellation whose distance would have to lie in a gap of $\mathcal{D}_{3,3}$, the set of distances between two centers of the tessellation introduced in Definition \autoref{def:distsets}. 

Throughout this section, $R$, $r$ and $e$ denote the circumradius, the inradius and the edge length of a regular $m$-gon of angle $2\pi/q$.

The two families X$_1$ and X$_2$ are excluded by the following basic fact.

\begin{lemma}[Basic separation] \label{lem:sep}
Two distinct centers of $m$-gons of $\{m,q\}$ are at distance at least $2r$, with equality exactly when the two $m$-gons share an edge.
\end{lemma}

\begin{proof}
The open discs of radius $r$ about the two centers are inscribed in different $m$-gons of the tessellation, hence disjoint, so the distance between the centers is at least $2r$. The discs are tangent only when the two $m$-gons share an edge, and then they touch at its
midpoint.
\end{proof}

\begin{figure}[!htbp]
\centering
\includegraphics{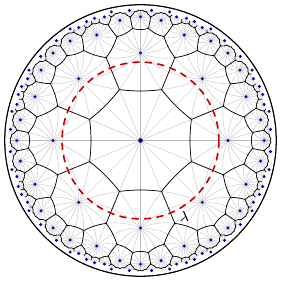}\hfill\includegraphics{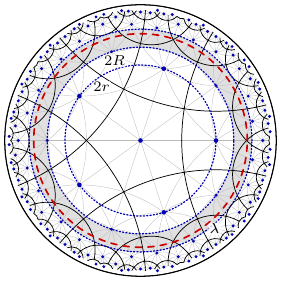}\hfill\includegraphics{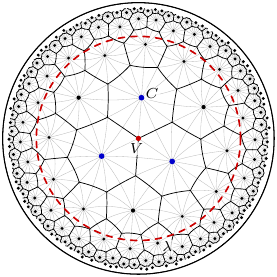}
\caption{ Gaps in the distance set $D_{3,3}$. \textbf{Left:} X$_1$ ($t=4$) in $\{8,3\}$. The dashed circle about a center has radius $\lambda$, the side of the triangle of $\Dp344$ joining its vertices of angle $\pi/8$. Since the inscribed discs are disjoint, no other center is that close. \textbf{Middle:} X$_4$ in $\{5,4\}$. Centers lie at distance $2r$, $2R$ or greater than $2r+e$ (the dotted circles have radii $2r$ and $2R$, and the shaded annulus $2R<d<2r+e$ contains no center). No center lies on the dashed circle, whose radius is the length of a side of the triangle of $\Dp555$. \textbf{Right}: X$_3$ in $\{7,3\}$ around a vertex $V$, with the three centers at distance $R$ from $V$ in blue, one of them labeled $C$ as in the proof of Proposition~\ref{prop:X3}. No two centers on the dashed circle (whose radius is the length of the side $VW$ of the triangle of $\Dp377$ in the proof) subtend the angle $\frac\pi3$ at $V$.}
\label{fig:spurious}
\end{figure}

\begin{proposition}
\label{prop:X1}
\textup{X$_1$:} $\Dp3tt\not\subset\Dp23{2t}$ for $t\ge 4$.
\end{proposition}

\begin{proof}
By Proposition~\ref{prop:crit}, as explained at the beginning of this section, in case this inclusion holds then the two vertices of $T_1$ with angle $\frac\pi t$ are centers of $2t$-gons of $\{2t,3\}$, and the distance between them is the length $\lambda$ of the side of $T_1$ opposite to the angle $\frac\pi3$. Write $c=\cos\frac\pi t$. By \eqref{eq:cos} and by Remark~\ref{rem:mq} with $q=3$ and $m=2t$,
$$\cosh\lambda=\frac{\frac12+c^2}{1-c^2},\qquad
\cosh 2r=2\cosh^2r-1=\frac{c}{1-c}=\frac{c+c^2}{1-c^2}.$$

Hence
$$\cosh 2r-\cosh\lambda=\frac{c-\frac12}{1-c^2}>0,$$
because $c\ge\cos\frac\pi4=\frac1{\sqrt2}>\frac12$ for $t\ge4$. Thus $\lambda<2r$, which
contradicts Lemma~\ref{lem:sep}.
\end{proof}

\begin{proposition}
\label{prop:X2}
\textup{X$_2$:} $\Dp{2t}{3t}{6t}\not\subset\Dp23{6t}$ for $t\ge 2$.
\end{proposition}

\begin{proof}
By Proposition~\ref{prop:crit}, all three vertices of $T_1$ must be centers of $6t$-gons of $\{6t,3\}$ if we had the inclusion. Write $\theta=\pi/6t$, so that the angles of $T_1$ are $3\theta$, $2\theta$ and $\theta$, and let $\lambda$ be the length of the side opposite to the vertex of angle $\theta$. By \eqref{eq:cos} and by Remark~\ref{rem:mq} with $q=3$ and $m=6t$,
$$\cosh\lambda=\frac{\cos\theta+\cos2\theta\cos3\theta}{\sin2\theta\sin3\theta} =\frac{3\cos\theta+\cos5\theta}{\cos\theta-\cos5\theta},\qquad \cosh 2r=2\cosh^2r-1=\frac{\cos2\theta}{1-\cos2\theta}.$$
Both denominators are positive, so we get that $\cosh 2r>\cosh\lambda$ is equivalent to the inequality
$$4\cos3\theta\sin^2\theta=4\cos2\theta\cos\theta-3\cos\theta-\cos5\theta>0,$$
which holds because $3\theta=\frac \pi{2t}<\frac\pi2$. Thus $\lambda<2r$, which again contradicts Lemma~\ref{lem:sep}.
\end{proof}

The isolated candidates require a sharper statement, Lemma~\ref{lem:finesep} below, whose proof uses the following auxiliary fact of hyperbolic geometry.

\begin{lemma}\label{lem:chords} Let $q\in\{3,4\}$ and $H$ be an $m$-gon of $\{m,q\}$ with edges $E_0,\dots,E_{m-1}$ in cyclic order, and denote by $e$ the edge length. Let $E'$ be any edge of the tessellation, with endpoints $v,v'$ and perpendicular bisector $\beta$, and let $E\neq E'$ be an edge at $v$ and $E''\neq E'$ an edge at $v'$. Then $E$ and $E''$ lie on opposite sides of $\beta$, each at distance at least $\frac e2$ from it. In particular $d(E_i,E_{i+2})\ge e$.
\end{lemma}

\begin{proof}

Since $\beta$ is a mirror perpendicular to $E'$ at its midpoint, $v$ and $v'$ are at distance $\frac e2$ from $\beta$, on opposite sides. Let $\gamma$ be the perpendicular from $v$ to $\beta$. Then, $\gamma$ is half of $E'$ and its unit tangent vector $u$ at $v$ pointing away from $\beta$ has the same  direction as the prolongation of the edge $E'$ beyond $v$. The angle that $E$ and $u$ make at $v$ is $\theta\le\pi-2\pi/q\le\pi/2$. Parametrize $E$ by
arc length, $\eta\colon[0,e]\longrightarrow \mathbb D$, with $\eta(0)=v$.

\vspace{0.5em}

\textbf{Claim:} $t\longmapsto d(\eta(t),\beta)$ is a non-decreasing function.

After applying an isometry if needed, we  assume $\eta:[0,e]\longrightarrow \mathbb{D}$  with $v=\eta(0)$ on the imaginary axis, and $\beta=(-1,1)$. If $\delta=d(v,\beta)$, a direct computation with~\cite[(7.20.5)]{Beardon} gives
$$\sinh d(\eta(t),\beta)=\sinh \delta\,\cosh t+\cosh \delta\,\sinh t\,\cos\theta.$$
Both coefficients are non-negative since $\theta\leq \pi/2$ and $\cosh t$, $\sinh t$ are non-decreasing for $t \geq 0$, so $d(\eta(t),\beta)$ is also non-decreasing for $t\ge 0$.

As a consequence, the distance to $\beta$ does not decrease along $E$, thus every point of $E$ is at a distance at least $e/2$ from $\beta$, and $E$ stays on the same side as  $v$. The same holds for $E''$ on the side of $v'$. Any path from $E$ to $E''$ crosses $\beta$, hence it has length at least $e$.

For the statement about $E_i$ and $E_{i+2}$, take $E'=E_{i+1}$.
\end{proof}

 We shall use that $\kappa=\cos\frac\pi7$ satisfies $0.899<\kappa<1$, since $\cos x\ge 1-\frac{x^2}{2}$. In particular, $\kappa>\frac23$ and $2\kappa^2>1.6>1+\frac1{\sqrt3}$.

\begin{lemma}[Fine separation]
\label{lem:finesep}

In the underlying $\{m,q\}$-tessellations of X$_3$ and X$_4$, the following statements hold:
\begin{enumerate}[\normalfont(i)]
\item In $\{7,3\}$, two distinct centers are at distance $2r$ (when the corresponding heptagons share an edge) or at least $2r+e$ (otherwise).
\item In $\{5,4\}$, two distinct centers are at distance $2r$ (when the corresponding pentagons share an edge), exactly $2R$ (when the pentagons share just one vertex), or at least $2r+e$ (otherwise).
\end{enumerate}
\end{lemma}

\begin{proof}
    Let $z_1\neq z_2$ be the centers of two polygons $H_1$ and $H_2$ of the $\{m,q\}$-tessellation. Suppose first that $H_1\cap H_2\neq \emptyset$. If they share an edge, then $d(z_1,z_2)=2r$; otherwise, they would share just one vertex $v$, which can happen only if $q\geq 4$, that is, if $\{m,q\}=\{5,4\}$. In that situation, $H_1$ must be the image of $H_2$ under the half-turn around $v$ and $d(z_1,z_2)=2d(z_1,v)=2R$.

    Assume now that $H_1\cap H_2=\emptyset$,  and let $\ell$ be the geodesic segment from $z_1$ to $z_2$; it leaves $H_1$ at a point $w_1$ and enters $H_2$ at a point $w_2$, thus $d(z_j,w_j)\geq r$ for $j=1,2$. Then, it suffices to show that $d(w_1,w_2)\geq e$ in order to give a complete proof of the statement. The underlying idea is that $\ell$ must cross a polygon adjacent to $H_1$ between two non-adjacent edges, and the distance between any two non-adjacent edges of a $m$-gon of the tessellation is at least $e$. The former follows directly from Lemma \autoref{lem:chords}:
    \begin{itemize}
        \item In $\{5,4\}$, any pair of non-adjacent edges of a pentagon $H$ is of the form $(E_i, E_{i+2})$. Then Lemma \autoref{lem:chords} states that their distance is at least $e$.
        \item In $\{7,3\}$, any pair of non-adjacent edges of a heptagon $H$ is of the form $(E_i,E_{i+2})$, whose distance is at least $e$ by Lemma \autoref{lem:chords}, or $(E_i,E_{i+3})$. Let us show that the distance is at least $e$ also in this latter case. Let $C$ be the center of $H$, $d(C, E_i)=d(C,E_{i+3})=r$, and denote by $L$ and $L'$ the lines containing $E_i$ and $E_{i+3}$. The perpendiculars $P$ and $P'$ from $C$ to $L$ and $L'$ form an angle $6\pi/7$ and the reflection in the bisector $B$ of this angle swaps both lines. Then, the common perpendicular $L''$ to $L$ and $L'$, of length $\delta$, meets $B$ orthogonally at its midpoint, and $L''$, $L$, $P$ and $B$ determine a quadrilateral of angles $\pi/2$, $\pi/2$, $3\pi/7$ and $\pi/2$. 

        \noindent
        The side opposite to the angle which is not right has length $\delta/2$, by \cite[Theorem~7.17.1]{Beardon},
        $$\cosh\frac\delta2=\cosh r\,\sin\frac{3\pi}7=\frac{\sin(3\pi/7)}{2\sin(\pi/7)}=\frac{3-4\sin^2(\pi/7)}{2}=\frac{4\kappa^2-1}{2}=4\kappa^3-2\kappa$$
        with $\kappa=\cos(\pi/7)$, by \eqref{eq:coinc7}. By \eqref{eq:case73}, $\cosh (e/2)=2\kappa/\sqrt{3}$ and $\delta>e$ if $4\kappa^3-2\kappa>2\kappa/\sqrt{3}$. As $\kappa >0$, an equivalent condition will be $2\kappa^2>1+1/\sqrt{3}$,  which holds true, so the distance between $E_i$ and $E_{i+3}$ is $\delta>e$.
    \end{itemize}

    Now, we distinguish two cases depending on the location of $w_1$ in $H_1$:

    \emph{Case 1: $w_1$ is a vertex of $H_1$.}  Then, $\ell$ belongs to a mirror of $\Delta(2,q,m)$.
    
    In the case of $\{7,3\}$, the three edges at $w_1$ make angles $2\pi/3$ with each other, so the edge not belonging to $H_1$ lies in $\ell$, on the side of $w_1$ opposite to $z_1$. This edge $E$ is shared by two heptagons adjacent to $H_1$, so $w_2\in \ell$ is not before the other endpoint of $E$ and $d(w_1,w_2) \ge  \text{length} (E) = e$.
    
    In the case of $\{5,4\}$, the mirror continues beyond $w_1$ as the symmetry axis of a pentagon $H'$, opposite to $H_1$ in $w_1$, so $H'\neq H_2$. Then, $\ell$ crosses $H'$ completely before reaching $w_2$, from $w_1$ through the center of $H'$ to the midpoint of the edge opposite to $w_1$, thus $d(w_1,w_2)\geq R+r$. But $R+r>e$ as $R>r$ (trivial) and $2r>e$ using the formulas in \eqref{eq:case54}:
    $$2r>e\Longleftrightarrow \cosh \tfrac{e}{2} <\cosh r\Longleftrightarrow  \frac{\cosh\frac e2}{\cosh r}=2\sigma\sigma'=2\cos\frac\pi5\sin\frac\pi5=\sin\frac{2\pi}5<1.$$

    \emph{Case 2: $w_1$ is in the interior of an edge $E$ of $H_1$.} Let $H'$ be the polygon meeting $H_1$ at $E$ and $w'$ the point where $\ell$ leaves $H'$, $H'\neq H_2$. If $w'$ lies on an edge $E_1$ of $H'$ non adjacent to $E$, then $d(w_1,w_2)\geq d(w_1,w')\geq d(E,E_1)\geq e$, and we are done. 
    Otherwise, $w'$ lies in an edge $E_1$ adjacent to $E$ at a vertex $v\in H_1$, and the situation goes as follows:
    \begin{itemize}
        \item In $\{7,3\}$, this cannot happen: $v$ is a vertex of $H_1$ and the edge meeting at $v$ not belonging to $H_1$ is $E_1$, which lies in the mirror through $z_1$ and $v$. This mirror and the geodesic that contains $\ell$ can only meet in one point ($z_1$ by construction), so $w'\notin E_1\cap \ell$, a contradiction.
        \item In $\{5,4\}$, let $H_1,H',H'',H'''$ be the four pentagons at $v$ in cyclic order, with $E_1=H'\cap H''$, and $\ell$ enters $H''$. Note that $H''\neq H_2$ as $H_2\cap H_1=\emptyset$, so $\ell$ leaves $H''$ in a point $w''$. If $w''$ lies in an edge non adjacent to $E_1$, $d(w_1,w_2) \ge d(w',w'')\geq e$. Otherwise, $w''$ lies in some edge $E_2$ of $H''$ adjacent to $E_1$. Since the edge $E_3=H''\cap H'''$ lies in the same complete geodesic that $E$, $E_3$ is not crossed by $\ell$ and $E_2\neq E_3$ is adjacent to $E_1$ at its other endpoint $v'$. By Lemma \autoref{lem:chords}, $d(w_1,w_2)\geq d(w_1,w'')\geq d(E,E_2)\geq e$.
    \end{itemize}
    In any case,  $d(z_1,z_2)=d(z_1,w_1)+d(w_1,w_2)+d(w_2,z_2)\ge 2r+e$ as $\ell$ is a geodesic.
\end{proof}

\begin{proposition}
\label{prop:X4}
\textup{X$_4$:} $\Dp555\not\subset\Dp245$.
\end{proposition}

\begin{proof}
    By Proposition~\ref{prop:crit}, all three vertices of $T_1$ must be centers of pentagons of $\{5,4\}$ if we had the inclusion and $T_1$ is equilateral with angle $\pi/5$ and sidelength $\lambda$. Let $\sigma=\cos(\pi/5)=(1+\sqrt 5)/4$ and $\sigma'=\sin(\pi/5)$, by \eqref{eq:cos} and \eqref{eq:case54}
    $$\cosh \lambda=\frac{\sigma+\sigma^2}{1-\sigma^2}=\frac{\sigma}{1-\sigma}=2+\sqrt{5},\quad \quad \cosh 2R=\frac{2\sigma^2}{\sigma'^2}-1=1+\frac{4}{\sqrt5}.$$

    Clearly, $\lambda > 2R$ as $2+\sqrt 5>1+4/\sqrt 5$. Again, using the formulas in \eqref{eq:case54} we have:
    $$\cosh 2r=\frac{5+2\sqrt 5}{5},\quad \sinh 2r=\frac{2\sqrt{5+5\sqrt 5}}{5},\quad \cosh e=\frac{1+\sqrt 5}{2}, \quad \sinh e=\frac{\sqrt{2+2\sqrt 5}}{2}.$$

    Therefore, $\lambda <2r+e$:
    \begin{align*}
        \cosh(2r+e)&=\cosh 2r\cosh e+\sinh 2r\sinh e =\left(\frac{3}2+\frac{7}{10}\sqrt 5\right)+\frac{2\sqrt{15+5\sqrt 5}}{5}\\
        &>\left(\frac{3}2+\frac{7}{10}\sqrt 5\right)+\left(\frac{1}2+\frac{3}{10}\sqrt 5\right)=2+\sqrt 5=\cosh \lambda.
    \end{align*}

    Consequently, $2R<\lambda<2r+e$, which implies $\lambda$ is not a distance between two centers of $\{5,4\}$ by Lemma \autoref{lem:finesep}(ii), giving a contradiction.
\end{proof}

The proof of the impossibility of $X_3$ is a little trickier. It is not enough to consider the distance between two vertices of $T_1$ that are centers of heptagons in $\{7,3\}$, since it is greater than $2r+e$, but we can reproduce a similar argument considering other centers of the tessellation.

\begin{proposition} \label{prop:X3}
\textup{X$_3$:} $\Dp377\not\subset\Dp237$.
\end{proposition}

\begin{proof}
    By Proposition~\ref{prop:crit}, if this inclusion exists then the two vertices of the triangle $T_1=WW'V$ of angle $\pi/7$ are  centers $W$, $W'$ of heptagons of the $\{7,3\}$-tessellation, and the vertex $V$ of angle $\pi/3$ is a vertex of some heptagon. Since the rotation $\rho$ through $2\pi/3$ about $V$ is an element of $\Delta(2,3,7)$, it maps centers of the tessellation into centers. Then, the six points $\rho^k(W)$ and $\rho^k(W')$ with $k=0,1,2$ are centers, all at distance $\lambda=d(W,V)=d(W',V)$ from $V$. If  $\kappa=\cos\pi/7$ and $\kappa'=\sin \pi/7$, by \eqref{eq:cos}
    $$\cosh \lambda=\frac{\kappa/2+\kappa}{\sqrt{3}\kappa'/2}=\frac{\sqrt3 \kappa}{\kappa'}, \qquad \sinh \lambda=\sqrt{\frac{4\kappa^2-1}{1-\kappa^2}}.$$

    By construction, the geodesics joining $V$ with these six points leave $V$ in six directions separated by an angle $\pi/3$. Denote by $C$ the center of some heptagon with vertex $V$, so that $d(C,V)=R$. The geodesic joining $V$ with $C$ makes an angle $\theta\leq \pi/6$ with one of the directions; let $W''=\rho^k(W)$ or $\rho^k(W')$ be the corresponding center and  $s=d(C,W'')$. From the auxiliary triangle $CVW''$, by \eqref{eq:cos} and \eqref{eq:case73} we can compute  
    \begin{equation}\label{eq:side}
        \cosh s= \cosh R\cosh \lambda-\cos \theta \sinh R\sinh \lambda=\frac{\kappa^2}{\kappa'^2}-\frac{\cos \theta}{\sqrt 3}\mu,
    \end{equation}
    where, using \eqref{eq:coinc7} twice and the fact that $-4\kappa^2+2\kappa+2=\frac{1}{2\kappa}$,
    $$\mu=\frac{\sqrt{(4\kappa^2-3)(4\kappa^2-1)}}{1-\kappa^2}=\frac{\sqrt{16\kappa^4-16\kappa^2+3}}{1-\kappa^2}=\frac{\sqrt{-4\kappa^2+2\kappa+2}}{1-\kappa^2}=\frac{1}{\sqrt{2\kappa}(1-\kappa^2)}.$$

    Notice that $s>2r$, as $\cosh s>\cosh 2r$ by \eqref{eq:side}. Indeed, the fact that $2< \sqrt{6\kappa}$ and \eqref{eq:case73} give 
    $$\cosh s \geq \frac{\kappa^2}{\kappa'^2}-\frac{1}{\kappa'^2\sqrt {6\kappa}}=\frac{2\kappa^2-2/\sqrt{6\kappa}}{2\kappa'^2}>\frac{2\kappa^2-1}{2\kappa'^2}=\cosh 2r.$$

    Again, using the formulas in \eqref{eq:case73} we have
    $$\sinh 2r=\frac{\sqrt{4\kappa^2-3}}{2(1-\kappa^2)},\quad \cosh e=2\cosh ^2\tfrac{e}{2}-1=\frac{8\kappa^2-3}{3}, \quad \sinh e=\frac{4\kappa\sqrt{4\kappa^2-3}}{3}.$$

    Now, we can compute the explicit value of $\cosh(2r+e)$
    \begin{align*}
        \cosh(2r+e)&=\cosh 2r\cosh e+\sinh 2r\sinh e=\frac{(2\kappa^2-1)(8\kappa^2-3)}{6(1-\kappa^2)}+\frac{4\kappa(4\kappa^2-3)}{6(1-\kappa^2)}\\
        &=\frac{16\kappa^4+16\kappa^3-14\kappa^2-12\kappa+3}{6(1-\kappa^2)}=\frac{6\kappa^2-2\kappa}{6(1-\kappa^2)}=\frac{\kappa(3\kappa-1)}{3(1-\kappa^2)},
    \end{align*}
where we have used \eqref{eq:coinc7} twice. 
    But \eqref{eq:side}, the inequality   $\cos \theta\geq \sqrt 3/2$ and the fact that $\frac{3}{2\kappa\sqrt {2\kappa}}>1$, give us $s<2r+e$:
    $$\cosh s \leq \frac{\kappa^2}{\kappa'^2}-\frac{1}{2\kappa'^2\sqrt {2\kappa}}=\frac{3\kappa^2-\frac{3}{2\sqrt{2\kappa}}}{3\kappa'^2}=\frac{\kappa\left(3\kappa-\tfrac{3}{2\kappa\sqrt {2\kappa}}\right)}{3(1-\kappa^2)}<\frac{\kappa(3\kappa-1)}{3(1-\kappa^2)}=\cosh(2r+e).$$

    Consequently, $2r<s<2r+e$, which implies $s$ is not a distance between two centers of $\{7,3\}$ by Lemma \autoref{lem:finesep}(i), giving a contradiction.
\end{proof}

We can now complete the proof of the Main Theorem, stated in the introduction (that is, of Singerman's classification).

\begin{proof}[Proof of Main Theorem]
    By Proposition \autoref{prop:arith}, the pair of signatures in every inclusion of triangle groups is admissible. Hence, it is one of the entries in  Table~\ref{tab:candidates}, by Theorem~\ref{thm:enum}.  By 
    Propositions~\ref{prop:X1}, \ref{prop:X2}, 
  \ref{prop:X4} and \ref{prop:X3} it is not one of X$_1$, \dots, X$_4$, and by Section~\ref{sec:exist} all the other entries are inclusions.
\end{proof}

\subsection*{Acknowledgements}
{\sloppy This work was partially supported by the Severo Ochoa Programme for Centres of Excellence in R\&D (CEX2023-001347-S), funded by MCIN/\allowbreak AEI/\allowbreak 10.13039/\allowbreak 501100011033, Spain, by the project ``Extremos de estructuras geométricas en superficies hiperbólicas de tipo finito'' (UAM Avanza 2026, ref.~2026/00263/001), funded by the Universidad Autónoma de Madrid, and by the FPU grant FPU24/01163 of the Ministerio de Ciencia, Innovación y Universidades, Spain.\par}

\subsection*{Use of AI tools}

The approach of this article, namely the vertex criterion, the counting conditions and the certification of the inclusions by distances, was developed by the authors before any use of AI tools. During the preparation of the manuscript the authors used Claude (Anthropic) as an assistant, for drafting and editing parts of the text, for exploring and checking arguments and computations, in particular in Section~\ref{sec:nonexist}, and for producing the figures. All statements and proofs have been verified by the authors, who take full responsibility for the content.

\bibliographystyle{amsplain}
\bibliography{references}

\end{document}